\documentclass[11pt,a4paper]{article}
\usepackage[T1]{fontenc}
\usepackage{lmodern,amsmath,amssymb,amsthm,mathtools}
\usepackage[margin=25mm]{geometry}
\usepackage{microtype,enumitem,booktabs,longtable,array,needspace}
\usepackage[hidelinks]{hyperref}
\usepackage{fancyhdr}
\setlist[enumerate]{leftmargin=*,itemsep=3pt}
\setlist[itemize]{leftmargin=*,itemsep=3pt}
\newtheorem{theorem}{Theorem}[section]
\newtheorem{lemma}[theorem]{Lemma}
\newtheorem{proposition}[theorem]{Proposition}
\newtheorem{corollary}[theorem]{Corollary}
\newtheorem{main}{Theorem}

\newtheorem*{application}{Application of Theorem F}
\theoremstyle{definition}
\newtheorem{definition}[theorem]{Definition}
\newtheorem{example}[theorem]{Example}

\newcommand{\op}{\mathrm{op}}

\newcommand{\DC}{\mathsf D_C}
\newcommand{\Att}{\mathsf{Att}_C}
\newcommand{\cl}{\operatorname{cl}}
\newcommand{\Cont}{\operatorname{Cont}}
\newcommand{\Aut}{\operatorname{Aut}}

\newcommand{\id}{\mathrm{id}}
\newcommand{\Irr}{\operatorname{Irr}}
\newcommand{\Bsig}{\mathcal B_\sigma}
\newcommand{\down}{\mathord\downarrow}
\newcommand{\up}{\mathord\uparrow}
\newcommand{\Loc}{\mathsf{Loc}}
\newcommand{\LS}{\mathsf{Loc}^{\mathrm{sel}}}
\newcommand{\LC}{\mathsf{Loc}_C}
\newcommand{\MC}{\mathsf M_C}
\newcommand{\Dcpo}{\mathsf{DCPO}}
\newcommand{\SL}{\mathcal L}
\newcommand{\Om}{\mathcal O}
\newcommand{\Pt}{\operatorname{Pt}}
\newcommand{\Sel}{\operatorname{Pt}_C}
\newcommand{\Cl}{\operatorname{Cl}}
\newcommand{\one}{\mathbf 1}
\newcommand{\two}{\mathbf 2}
\newcommand{\Si}{\mathbb S}
\newcommand{\hull}[2]{\overline{#1}^{\,#2}}

\title{Stone-type duality and Artin gluing\protect\\for Scott-open lattices}
\author{%
Weng Kin Ho\textsuperscript{1}, Qingyu He\textsuperscript{2}, Bei Liu\textsuperscript{3},\\[2pt]
Kyra Saanvi\textsuperscript{1}, Luoshan Xu\textsuperscript{2}, and Dongsheng Zhao\textsuperscript{1}\\[11pt]
\small\textsuperscript{1}National Institute of Education, Nanyang Technological University,\\[-1pt]
\small 1 Nanyang Walk, Singapore 637616\\[5pt]
\small\textsuperscript{2}College of Mathematics, Yangzhou University,\\[-1pt]
\small Yangzhou 225002, China\\[5pt]
\small\textsuperscript{3}School of Mathematical Sciences, Hebei Normal University,\\[-1pt]
\small Shijiazhuang 050024, China}
\hypersetup{pdftitle={Stone-type duality and Artin gluing for Scott-open lattices},
pdfauthor={Weng Kin Ho, Qingyu He, Bei Liu, Kyra Saanvi, Luoshan Xu, Dongsheng Zhao}}
\date{14 December 2026}
\begin{document}
\maketitle

\begin{abstract}
For a dcpo $P$, the points of its Scott locale need not all come from
elements of $P$. We select those points whose closures are $C$-compact
in the lattice of closed sublocales. The dcpo is pre-sober when this
selection recovers exactly its elements. By requiring locale maps to
preserve selected points, we obtain a Stone-type equivalence between
pre-sober dcpos and the locales reconstructed from their selected points.
We characterize selection by continuity at a point of the natural map
from the sobrification into the Scott space of the closed-set lattice.

For Artin gluing, let $U$ be an open sublocale of $X$ and $Z$ its closed
complement. Suppose both are reconstructible. For each closed sublocale
$F$ of $U$, consider the trace on $Z$ of the closure of $F$ in $X$.
We prove that $X$ is reconstructible precisely when each such trace is
generated, as a closed sublocale of $Z$, by the corresponding traces
of the individual selected points of $U$ lying in $F$. This gives a
canonical correction of the gluing and a coreflection for maps that
preserve selection on each fibre. We also prove recognition and gluing
results over arbitrary open covers and classify the posets representing
a given Scott locale. If two nonisomorphic posets represent it, one
can already delete a single point from its greatest representation
and recover the same Scott opens by restriction.
\end{abstract}

\clearpage

\section{Introduction}\label{sec:intro}

\subsection{Whose answers are these?}\label{sec:answers}

Let us describe a point $t$ of a topological space $T$ by recording, for each
open set $V$ of $T$, the answer to the question: does $t$ belong to $V$?
Writing $1$ for yes and $0$ for no, we obtain a map
\[
 e_t:\Om(T)\longrightarrow\two=\{0<1\},\qquad
 e_t(V)=1\quad\Longleftrightarrow\quad t\in V.
\]
If $T$ is $T_0$, the answers determine $t$ uniquely. Suppose, however, that
we are given the lattice of open sets and a collection of answers. How do we
tell whether there was a point giving those answers in the first place?

Consider, for instance, the following particularly simple prescription:
\begin{equation}\label{eq:yes}
                     e(V)=1\quad\Longleftrightarrow\quad V\ne\varnothing.
\end{equation}
In the Sierpi\'nski space $\{0,1\}$, whose only nonempty proper open set is
$\{1\}$, these are precisely the answers given by $1$. We shall see shortly
that there are Scott spaces in which~\eqref{eq:yes} satisfies all the usual
laws of open-set membership, although no point of the space gives these answers.

What are these laws? A point belongs to a union if and only if it belongs to
at least one of the sets in the union. It belongs to a finite intersection if
and only if it belongs to every one of the sets in the intersection. Thus
$e_t$ preserves arbitrary joins and finite meets, including the empty operations.
These are just the operations preserved by inverse images of continuous maps.

It is here that the language of locales is useful. A locale $X$ is specified
by its lattice of opens $\Om X$, a complete lattice in which finite meets
distribute over arbitrary joins. Such a lattice is called a \emph{frame}.
A map of locales $g:X\to Y$ is specified by its inverse image
$g^*:\Om Y\to\Om X$, which preserves the two operations above. In particular,
if $\one$ denotes the one-point locale, then $\Om\one=\two$, and a
\emph{point} $x:\one\to X$ is given by just such a system of answers
$x^*:\Om X\to\two$. We write $\Loc$ for the category of locales and $\Pt(X)=\Loc(\one,X)$ for the set of points of $X$
\cite{Johnstone,PP}.

There is an economical way of recording all the answers of $x$. Take the join
of the opens to which $x$ answers no. Since $x^*$ preserves arbitrary joins,
this is itself an open missed by $x$, indeed the largest such open. Thus
\begin{equation}\label{eq:point}
 p_x=\bigvee\{V\in\Om X:x^*(V)=0\},\qquad
 x^*(V)=1\quad\Longleftrightarrow\quad V\nleq p_x.
\end{equation}
The finite-intersection law says that $p_x$ is a proper meet-prime:
$p_x\ne 1_{\Om X}$ and $V\wedge W\le p_x$ implies $V\le p_x$ or $W\le p_x$.
Conversely, each such prime gives a point by~\eqref{eq:point}.

When $X$ is the locale of opens of $T$, the complement $F=T\setminus p_x$
is a nonempty \emph{irreducible} closed set: if two closed sets cover $F$,
one of them already covers it. This is exactly primeness expressed in terms
of closed sets. The answer to $V$ is now yes precisely when $V$ meets $F$.
For the original point $t$ we have $F=\cl_T\{t\}$, since an open set meets
$\cl_T\{t\}$ if and only if it contains $t$.

The space $T$ is \emph{sober} if every nonempty irreducible closed set arises
in this way from a unique $t$. In general, taking all locale points and
declaring $V$ to describe the points which answer yes to $V$ gives the
sobrification of $T$. The question for Stone duality in the present paper
is whether we can recover the original Scott space even when some of these
points have been added. More precisely, can we recognize the original
points by a rule intrinsic to the locale, and still recover every Scott open
of their order?

We already have a small test case. For a nonempty space, the rule
in~\eqref{eq:yes} preserves arbitrary unions. It respects finite intersections
precisely when any two nonempty opens meet. In terms of closed sets, this
says just that the whole space is irreducible. Must it be the closure
of one of its points?

\Needspace{8\baselineskip}
\subsection{The empty prime open in two Scott spaces}\label{sec:twoempty}

Let $P$ be a poset. A nonempty subset is directed if each pair of its
elements has an upper bound in the subset;
$P$ is a \emph{dcpo} if every directed subset has a supremum. An upper set
$V$ is \emph{Scott open} if every directed set whose supremum exists and
belongs to $V$ meets $V$. Write $\Sigma P$ for the resulting space,
$\SL P$ for its locale, $\sigma(P)=\Om(\SL P)$ for its opens and $C(P)$
for its Scott-closed subsets ordered by inclusion.

The closure of $t$ in $\Sigma P$ is $\down t$. Indeed, every closed set
containing $t$ is lower, and $\down t$ is closed under existing directed
suprema. Thus $s\le t$ precisely when every Scott open containing $s$
contains $t$. This is the specialization order of $\Sigma P$. For the
evaluation point $\eta_P(t):\one\to\SL P$, formula~\eqref{eq:point} reads
\begin{equation}\label{eq:principal}
 p_{\eta_P(t)}=P\setminus\down t,\qquad
 t\in V\quad\Longleftrightarrow\quad V\nsubseteq P\setminus\down t .
\end{equation}

Return to the chain $\two=\{0<1\}$. Its Scott space is the Sierpi\'nski space,
and its Scott locale will be denoted by $\Si$. There are just two points:
\begin{center}
\begin{tabular}{@{}cccc@{}}
\toprule
$t$ & Closure of $t$ & Largest open missed & Opens containing $t$\\
\midrule
$0$ & $\{0\}$ & $\{1\}$ & $\{\two\}$\\
$1$ & $\two$ & $\varnothing$ & $\{\{1\},\two\}$\\
\bottomrule
\end{tabular}
\end{center}
As we pass from $0$ to $1$, the closure increases and the largest open
missed decreases. In particular, the empty prime open represents the greatest
element. This calculation illustrates~\eqref{eq:principal} in a sober space.
What happens if the empty set is prime but $P$ has no greatest element?

Johnstone's dcpo $J$ \cite{Johnstone81} gives just this situation. Its
elements are $(m,n)$ with $m\in\mathbb N$ and $n\in\mathbb N\cup\{\infty\}$,
where $\infty$ is above every natural number. The order is given by
\[
 (m,n)\le (r,s)\quad\Longleftrightarrow\quad
 (m=r\text{ and }n\le s)\quad\text{or}\quad(s=\infty\text{ and }n\le r).
\]
A directed set either contains a maximal element of $J$, which is then its
greatest member, or lies in one column, where its supremum exists.
Every nonempty Scott open contains some $(m,n)$ with $n$ finite: if it
contains $(m,\infty)$, use the directed column below that point. By upperness
it then contains $(r,\infty)$ for every $r\ge n$. Hence any two nonempty
Scott opens meet. Yet the distinct column tops are incomparable maximal
elements. There is no greatest element.

Thus the very same prescription~\eqref{eq:yes} gives a point of $\SL J$,
but it cannot be evaluation at any element of $J$, for that would require
$\down t=J$. The difficulty is not confined to dcpos lacking a greatest
element. Isbell constructed a complete lattice $I$ with a non-sober Scott
space \cite{Isbell82}. There the empty prime open already represents the
greatest element, and the extra point must come from a different prime.

\subsection{Which points shall we retain?}\label{sec:intro-C-selection}

The closed sets $\down t$ have a property stronger than irreducibility.
Let $\mathcal A$ be a Scott-closed family in the complete lattice $C(P)$.
If $\bigvee\mathcal A$ contains $\down t$, then $\down t$ already belongs
to $\mathcal A$. To see why, recall that the union of such a family is itself
Scott closed \cite[Proposition~4.1]{HZ}. Its join is therefore its union.
Some member contains $t$, hence contains $\down t$, and the family is lower.

Notice the two orders here. Each member of $\mathcal A$ is Scott closed
in $P$; the family itself is lower and closed under directed joins in
$C(P)$. An arbitrary union of Scott-closed sets need not be Scott closed.

This observation suggests the following test from the $C$-approximation
theory of Ho and Zhao \cite{HZ}. In a complete lattice $M$ call $k$
\emph{$C$-compact} if, for every Scott-closed $\mathcal A\subseteq M$,
\begin{equation}\label{eq:compact}
                  k\le\bigvee_M\mathcal A\quad\Longrightarrow\quad
                  k\in\mathcal A .
\end{equation}
Write $\kappa(M)$ for the set of such elements. We allow the empty family
in~\eqref{eq:compact}. The earlier convention used nonempty families
\cite[Definitions~3.1 and~4.2]{HZ}. The only change to $\kappa(M)$ is
the exclusion of $\bot_M$: the empty test fails precisely there. In particular
we keep $\varnothing$ in $C(P)$ but do not count it as a point.
More generally, for elements $a,b$ of a poset we say that $a$ is
\emph{beneath} $b$, written $a\prec b$, if $a\in A$ for every Scott-closed
set $A$ whose supremum exists and is at least $b$. Thus~\eqref{eq:compact}
says $k\prec k$.

Why does this test give points at all? For $A,B\in C(P)$ apply it to the
Scott-closed family $\down A\cup\down B$ in $C(P)$. Its join is $A\cup B$.
Thus any $C$-compact $F$ covered by $A$ and $B$ is contained in one of
them. We have obtained, in order,
\begin{equation}\label{eq:three}
 \{\down t:t\in P\}\ \subseteq\ \kappa(C(P))\
 \subseteq\ \{F\in C(P):F\text{ is nonempty and irreducible}\}.
\end{equation}
Sobriety says that the two ends agree. A dcpo $P$ is \emph{pre-sober}
when the first inclusion is an equality \cite[Remark~5.3]{HZ}.

The distinction is visible in our two non-sober examples. Every complete
lattice is pre-sober \cite[Theorem~5.2 and Remark~5.3]{HZ}. Thus for Isbell's
lattice the first inclusion is an equality and the second is strict.
For Johnstone's dcpo even $J$ itself passes the test, so the first inclusion
is strict. Here is the argument of \cite[Remark~5.3(3)]{HZ}. Suppose that
$\mathcal A$ is Scott closed in $C(J)$ and has join $J$. For each $k$ some
member contains $(k,\infty)$, hence contains the whole strip
\[
 E_k=\{(m,n)\in J:n\le k\}.
\]
Each $E_k$ is Scott closed, so $E_k\in\mathcal A$ by lowerness. The strips
increase and their join in $C(J)$ contains every column top, since it
contains the entire finite part of each column. Their join is therefore
$J$, and Scott closedness gives $J\in\mathcal A$.

We can now dispense with the labels supplied by $P$. For a locale $X$,
write $\Cl(X)$ for the complete lattice of its closed sublocales, ordered
by inclusion. Taking closed complements identifies it with $(\Om X)^{\op}$.
For $X=\SL P$ this is just $C(P)$. The closure of a point $x$ is the
closed sublocale complementary to $p_x$. We put
\begin{equation}\label{eq:selection}
 \Sel(X)=\{x:\one\to X\mid\hull{\{x\}}{X}\in\kappa(\Cl(X))\}.
\end{equation}
These \emph{selected points} form a dcpo ordered by inclusion of their
closures. For a locale map
$g:X\to Y$, let $g_*$ be the order right adjoint of $g^*$. An open $V$
of $Y$ misses $gx$ exactly when $g^*(V)\le p_x$, or equivalently
$V\le g_*(p_x)$. Thus $p_{gx}=g_*(p_x)$.

What happens to the opens when we retain only these points? To answer this
question keep all locales as objects, but admit a map $g:X\to Y$ only if
$gx$ is selected whenever $x$ is selected. Denote the resulting category
by $\LS$. The sole point of $\one$ and both points of $\Si$ are selected.
Consequently
\begin{equation}\label{eq:probes}
 \LS(\one,X)\cong\Sel(X),\qquad
 \LS(X,\Si)\cong\Om X .
\end{equation}
Indeed, a map $\chi_V:X\to\Si$ is determined by the inverse image $V$
of the open $\{1\}$, and every choice of $V$ is possible. The composite
$\one\xrightarrow{x}X\xrightarrow{\chi_V}\Si$ answers our opening question
about membership. Thus every open is still available as a test. Whether
two different tests can give the same answers on all selected points is
another matter.

We prove that a map $\SL P\to X$ in $\LS$ is determined by what it does
to the evaluation points, and that any Scott-continuous assignment of
selected points to the elements of a dcpo $P$ arises in this way. In other
words, we have an adjunction
\[
 \LS(\SL P,X)\cong\Dcpo(P,\Sel(X)),\qquad \SL\dashv\Sel ,
\]
where $\Dcpo$ denotes the category of dcpos and Scott-continuous maps.
The unit sends $t$ to evaluation at $t$. The counit
$\varepsilon_X:\SL(\Sel(X))\to X$ sends evaluation at a selected point $x$
back to $x$. Its inverse image takes an open to its trace on the selected points:
\begin{equation}\label{eq:counit}
 \varepsilon_X^*(V)=\{x\in\Sel(X):x^*(V)=1\}.
\end{equation}
Injectivity says that the selected points distinguish the opens of $X$.
Surjectivity says that every open of the \emph{intrinsic Scott topology}
of their order occurs in this way. Call $X$ \emph{reconstructible} if both
hold. Write $\LC$ for the full subcategory of $\LS$ on these locales and
$\DC$ for pre-sober dcpos and Scott-continuous maps. Restricting the
adjunction to the objects on which the unit and counit are isomorphisms
gives the equivalence
\begin{equation}\label{eq:duality}
        \SL:\DC\ \simeq\ \LC:\Sel .
\end{equation}
The antecedent on the closed-set side is the adjunction of Ho and Zhao
\cite[Theorem~6.4]{HZ}.
The restriction on maps matters even between reconstructible locales:
an extra point of Isbell's Scott locale gives a map $\one\to\SL I$ in
$\Loc$ which is not an arrow of $\LC$.

\subsection{What passes from one piece to the other?}\label{sec:intro-gluing}

There is a topological way to recognize the middle term of~\eqref{eq:three}.
Consider the inclusion
\[
 \iota:(\Sigma P)^s\longrightarrow\Sigma C(P),\qquad F\longmapsto F,
\]
where $(\Sigma P)^s$ is the sobrification of the Scott space of a dcpo $P$.
On the left the opens are the sets of irreducible closed sets meeting a
given Scott open of $P$. On the right we use the Scott topology of the
whole closed-set lattice. We prove that $\iota$ is continuous at $F$ if and
only if $F$ is $C$-compact. Thus $\iota$ is continuous at the extra point
$J$ in Johnstone's example, but discontinuous at every nonprincipal
irreducible closed set in Isbell's example. The domain here carries the
sobrification topology, which must be distinguished from the intrinsic
Scott topology of the irreducible-set order.

Now let $U$ be Scott open in $P$ and put $Z=P\setminus U$. If a selected
closed set meets $U$, what survives of it in $U$? We prove that intersection
with $U$ and Scott closure in $P$ give inverse correspondences between
such sets and the selected closed sets of $U$. Those contained in $Z$ are
precisely the selected closed sets of $Z$. In fact, the full approximation
relation underlying~\eqref{eq:compact} passes to the two pieces. Consequently
$P$ is pre-sober if and only if both $U$ and $Z$ are pre-sober.

Let us try to put the pieces back together. Suppose that $U$ is an open
sublocale of a locale $X$ and $Z$ its closed complement. If $F$ is closed
in $U$, it need not be closed in $X$. What must we add to $F$ in $Z$ to
make it closed? Writing $j:U\hookrightarrow X$ for the inclusion, the
least possible addition is
\begin{equation}\label{eq:trace}
                  T_X(F)= Z\cap\hull{j(F)}{X}.
\end{equation}
Indeed, $F$ and a closed sublocale $B$ of $Z$ are the two restrictions
of a closed sublocale of $X$ precisely when $T_X(F)\subseteq B$.
This is the description of Artin gluing in terms of closed sublocales
\cite{Niefield,FM}.

It is tempting to compute~\eqref{eq:trace} one point at a time. Consider a
convergent sequence with its limit $a$. The terms constitute a discrete
open part $U=\mathbb N$, and $Z=\{a\}$. No individual term has $a$ in its
closure. Yet $T_X(U)=\{a\}$. If we were told only how the closures of
individual terms meet $Z$, we could not distinguish this space from the
discrete space on the same set. One open we miss is the singleton $\{a\}$.

Our gluing theorem says exactly when this difficulty disappears. Suppose
$U$ and $Z$ are reconstructible. Then $X$ is reconstructible if and only if
for every closed sublocale $F$ of $U$,
\begin{equation}\label{eq:introglue}
 Z\cap\hull{j(F)}{X}
   =\bigvee_{\substack{x\in\Sel(U)\\x\in F}}^{\Cl(Z)}
                         \bigl(Z\cap\hull{\{jx\}}{X}\bigr).
\end{equation}
Here $x\in F$ means that $x$ factors through $F$. We select the points
in $U$, take their closures in $X$, and form the least \emph{closed}
sublocale of $Z$ containing the resulting traces. For closed sets of a
space the last operation takes the closure of their union.

The right-hand side furnishes a correction when equality fails. Take the
selected points of the two pieces with the order they inherit as ordinary
points of $X$, including comparisons across the pieces. The correction
equips this order with its intrinsic Scott topology. For the sequence this
makes $\{a\}$ open.

Which maps respect this construction? Designating $U$ amounts to giving
a map $X\to\Si$ with fibres $U$ and $Z$. We characterize the pairs of
maps on the fibres that assemble to a map over $\Si$. When the fibres are
reconstructible and the two maps preserve selected points, correction is
functorial, even as both fibres vary. It is right adjoint to the inclusion
of the full subcategory in which the total locale is also reconstructible.
The distinction between selection in a fibre and in the whole locale matters:
$a$ is selected in its singleton fibre but not in the convergent sequence
\cite[Example~4.4(1)]{HZ}.

For an open cover the pieces may overlap. We prove that an arbitrary locale
is reconstructible exactly when every member of an open cover is
reconstructible. Likewise the condition on maps can be tested on an open
cover of the \emph{source}. Maps preserving selected points and agreeing
on the overlaps glue uniquely, even before reconstruction is assumed.
For example, to prove pre-sobriety it suffices that on each Scott-open
piece of a cover the common upper bounds of any two elements form a
finitely generated upper set. Here we apply the property-$M$ argument
of He and Xu \cite{HX14} on each piece. For a different use of
$C$-approximation, in the study of quasicontinuity and Hoare powerdomains,
see He, Xu and Yang \cite{HXY16}.

\subsection{Did we recover the poset we started with?}\label{sec:intro-scope}

In the preceding example we kept the points and changed the opens. Let us
now keep the opens and change the points. Give $Q=\mathbb N$ its usual
order and let $P=\mathbb N\cup\{\infty\}$ be the chain obtained by adjoining
a greatest element. We use the Scott topology on each chain. Then
\[
\begin{aligned}
 C(Q)&=\{\varnothing\}\cup\{\down n:n\in\mathbb N\}\cup\{Q\},\\
 C(P)&=\{\varnothing\}\cup\{\down n:n\in\mathbb N\}\cup\{P\}.
\end{aligned}
\]
Indeed, the only lower set in $P$ missing from the second list is
$\mathbb N$, and its supremum in $P$ is $\infty$. Restriction to $Q$ is
an isomorphism of the two closed-set lattices. It sends
$\down\infty=P$ to $Q$. The point of $\SL Q$ answering yes to every
nonempty open has appeared again. This time we can say exactly what it
represents: the missing supremum of the chain.

This is an instance of Zhao and Fan's dcpo-completion \cite{ZF}. Every
Scott-continuous map $f:Q\to D$ to a dcpo has a unique Scott-continuous
extension to $P$, given at $\infty$ by $\bigvee_n f(n)$, since a directed
subset of $P$ without a greatest member is cofinal in $\mathbb N$.
In general the completion embedding $j_Q:Q\to E(Q)$ of a poset induces
an isomorphism of Scott locales. We show how completion compares with
selection: the order embedding
\[
 E(Q)\longrightarrow\kappa(C(Q)),\qquad
 z\longmapsto j_Q^{-1}[\down z]
\]
is onto exactly when $E(Q)$ is pre-sober. It is onto in the chain example.
For Johnstone's dcpo, completion adds nothing, yet selection still supplies
the extra point.

Thus a pre-sober dcpo is determined by its Scott locale among pre-sober
dcpos, but the same assertion with \emph{all posets} as the comparison
class need not hold. Even among dcpos, without a pre-sobriety hypothesis,
nonisomorphic orders can have isomorphic Scott locales \cite{HGJX};
see also the uniqueness results of Zhao and Xu \cite{ZX}. We conclude
by determining which subsets of the selected points of a fixed Scott
locale, with their inherited orders, represent that locale by their
intrinsic Scott topologies. Following Finch's method \cite{Finch}, the
orbits of these representations under locale automorphisms give the
order-isomorphism classes. We then show how to test uniqueness by
deleting just one point at a time. For a continuous dcpo the answer
depends on whether each noncompact element has a least element
strictly above it.

\clearpage
\section{Selected points and the adjunction}\label{sec:setup}

Suppose we have assigned to each element $p$ of a dcpo $P$ a selected
point $f(p)$ of a locale $X$. If this assignment is to come from a map
$g:\SL P\to X$, there is no choice as to what the inverse image of an
open $V$ must be:
\begin{equation}\label{eq:forced}
 p\in g^*(V)\quad\Longleftrightarrow\quad f(p)^*(V)=1.
\end{equation}
There are two questions. Is the set of such $p$ Scott open? And if it is,
will the resulting map carry \emph{every} selected point of $\SL P$ to a
selected point of $X$? In Johnstone's example we have prescribed the
images of the elements of $J$, but we have said nothing about the image
of the point represented by $J$ itself.

\subsection{The order of the selected points}\label{sec:pointorder}

We use the relation $\prec$ of Section~\ref{sec:intro-C-selection}, with
the empty test whenever its supremum exists. Directed sets are nonempty;
the dcpos themselves may be empty. We first record the consequences of
these conventions for the order in~\eqref{eq:selection}.

\begin{lemma}\label{lem:convention}
On a poset with a least element, admitting the empty test deletes just the
pair $(\bot,\bot)$ from the beneath relation of \cite[Definition~3.1]{HZ}.
On a poset without a least element nothing changes. In a complete lattice
$M$ every member of $\kappa(M)$ is nonzero and join-prime, and
$\kappa(M)$ is closed under directed joins computed in $M$.
\end{lemma}
\begin{proof}
Testing $a\prec b$ on $\down b$ gives $a\le b$ under either convention.
The empty set has a supremum precisely when there is a least element.
Its test can apply only at $b=\bot$, and $\bot$ belongs to every
nonempty lower set. This proves the first two assertions and excludes
$\bot_M$ from $\kappa(M)$.

If $k\in\kappa(M)$ and $k\le b\vee c$, use the Scott-closed family
$\down b\cup\down c$ in~\eqref{eq:compact} to get $k\le b$ or $k\le c$.
Now let $D\subseteq\kappa(M)$ be directed. If $\bigvee D\le\bigvee\mathcal A$
for a Scott-closed $\mathcal A\subseteq M$, each member of $D$ belongs
to $\mathcal A$. Hence $\bigvee D\in\mathcal A$, as required.
\end{proof}

For a point $x$ of $X$ put $c_x=\hull{\{x\}}{X}$. For $V\in\Om X$ write
$V^c$ for the complementary closed sublocale. Thus $c_x=p_x^c$, and
$x^*(V)=1$ says exactly that $c_x\nsubseteq V^c$.

\begin{proposition}[Selected points and traces of opens]\label{prop:seltrace}
Point closure induces an order isomorphism
\[
                 \Sel(X)\ \longrightarrow\ \kappa(\Cl(X)),\qquad x\longmapsto c_x .
\]
In particular $\Sel(X)$ is a dcpo. The trace
$V_C=\{x\in\Sel(X):x^*(V)=1\}$ of each $V\in\Om X$ is Scott open in
$\Sel(X)$. These traces define a map
$\Om X\to\sigma(\Sel(X))$ preserving arbitrary joins and finite meets.
\end{proposition}
\begin{proof}
The order on points is inclusion of closures, or reverse order of the
$p_x$. By Lemma~\ref{lem:convention} the open complement of any
$C$-compact closed sublocale is a proper meet-prime. It therefore
determines a unique point by~\eqref{eq:point}, selected by definition.
For a directed family $(x_i)$ of selected points, the lemma now gives
\begin{equation}\label{eq:directedpoints}
 c_{\sup_i x_i}=\bigvee_i^{\Cl(X)}c_{x_i},\qquad
 p_{\sup_i x_i}=\bigwedge_i^{\Om X}p_{x_i}.
\end{equation}
The trace $V_C$ is upper. If all $x_i$ miss $V$, then $V\le p_{x_i}$ for
every $i$, whence $V\le p_{\sup_i x_i}$. This proves Scott openness.
The asserted operations are preserved since each $x^*$ preserves them.
\end{proof}

The first question about~\eqref{eq:forced} is now answered. If $f$ is
Scott continuous, the set in question is $f^{-1}[V_C]$. We have made
no assumption that the points of $X$ distinguish its opens.

\subsection{Maps from and to the Sierpi\'nski locale}\label{sec:probes}

Recall that $\LS$ has all locales as objects. A locale map $g:X\to Y$
belongs to $\LS$ if $gx\in\Sel(Y)$ for each $x\in\Sel(X)$. Identities
and composites have this property. Moreover, $p_{gx}=g_*(p_x)$, where
$g^*\dashv g_*$ on opens. Since $g_*$ preserves arbitrary meets,
\eqref{eq:directedpoints} shows that $x\mapsto gx$ is monotone and
preserves directed suprema on selected points. Thus we have a functor
$\Sel:\LS\to\Dcpo$.

We saw in~\eqref{eq:probes} that maps from $\one$ recover the selected
points and maps to $\Si$ recover the opens. Can we also see the order
by looking at maps? Denote the two points of $\Si$ by
$i_0,i_1:\one\to\Si$, with $i_0<i_1$.

\begin{proposition}\label{prop:probes}
The bijections in~\eqref{eq:probes} are natural in $X$. For $x,y\in\Sel(X)$,
\[
 x\le y\quad\Longleftrightarrow\quad
 \text{there exists }b:\Si\to X\text{ in }\LS
 \text{ with }bi_0=x,\ bi_1=y .
\]
Such a map $b$, when it exists, is unique.
\end{proposition}
\begin{proof}
In a finite chain each nonempty lower set has a greatest element, so all
nonbottom elements are $C$-compact. Applying this to $\Cl(\one)$ and
$\Cl(\Si)$ shows that every point of these two locales is selected.
This gives the first bijection. For the second, the middle element $s$
of $\Om\Si=\{0<s<1\}$ can be sent to any $V\in\Om X$ by a unique
inverse image $\chi_V^*$. Every $\chi_V$ is allowed. Composition acts
on points in the usual way, and $\chi_Vg=\chi_{g^*V}$ for $g$ with
codomain $X$. This proves naturality. In particular $\chi_Vx=i_{x^*(V)}$.

The two evaluations identify $\Om\Si$ with
$\{(0,0),(0,1),(1,1)\}\subseteq\two\times\two$. The missing pair $(1,0)$
would describe an open containing $0$ but not $1$. Consequently the
only possible inverse image for $b$ is
\[
                  V\longmapsto\bigl(x^*(V),y^*(V)\bigr).
\]
It takes values in $\Om\Si$ exactly when $x\le y$, and then preserves
arbitrary joins and finite meets coordinatewise. Its two endpoint
values are selected, so $b$ belongs to $\LS$.
\end{proof}

\subsection{Why it suffices to test the evaluation points}\label{sec:evaltest}

To follow a point under $g:X\to Y$, we shall follow its closure.
For $F\in\Cl(X)$ let $g_\#F$ be the least closed sublocale of $Y$ whose
inverse image contains $F$. Such a least sublocale exists: inverse image
on closed sublocales preserves arbitrary intersections. More explicitly,
\begin{equation}\label{eq:closedimage}
 g_\#(V^c)=(g_*V)^c,\qquad
 g_\#F\subseteq B\quad\Longleftrightarrow\quad F\subseteq g^{-1}B .
\end{equation}
Indeed, for $B=W^c$ both sides of the equivalence reduce to $g^*W\le V$
when $F=V^c$. Thus $g_\#$ preserves all joins of closed sublocales and
$g_\#c_x=c_{gx}$. The latter identity follows also by observing that
a closed sublocale contains $gx$ exactly when its inverse image contains $x$.

For $X=\SL P$ we have $\Cl(X)=C(P)$ and
$c_{\eta_P(p)}=\down p$. We recall the short argument behind
\cite[Proposition~4.1 and Corollary~4.6]{HZ}, since it explains how
evaluation interacts with directed suprema. If $D\subseteq P$ is directed
with supremum $d$, then
\begin{equation}\label{eq:idealjoin}
                 \bigvee_{p\in D}^{C(P)}\down p=\down d .
\end{equation}
Every Scott-closed upper bound of the ideals contains $D$, hence $d$,
and $\down d$ itself is an upper bound. Now let $\mathcal A$ be Scott closed
in $C(P)$. If $D\subseteq\bigcup\mathcal A$, lowerness puts $\down p$ in
$\mathcal A$ for each $p\in D$. By~\eqref{eq:idealjoin}, $\down d\in\mathcal A$.
Thus $\bigcup\mathcal A$ is Scott closed and is the join of $\mathcal A$.
If this join contains $p$, lowerness again gives $\down p\in\mathcal A$.
Hence each evaluation point is selected and
\[
   \eta_P:P\longrightarrow\Sel(\SL P),\qquad
   \eta_P(p)^*(V)=1\quad\Longleftrightarrow\quad p\in V
\]
is an order embedding preserving directed suprema.

\begin{lemma}[The evaluation test]\label{lem:evaltest}
Let $P$ be a dcpo, $X$ a locale and $g:\SL P\to X$ an ordinary locale
map. The following conditions are equivalent:
\begin{enumerate}[label=\textup{(\roman*)}]
\item $g$ carries every selected point of $\SL P$ to a selected point of $X$.
\item $g\eta_P(p)$ is selected for each $p\in P$.
\item $g_\#:C(P)\to\Cl(X)$ preserves the beneath relation.
\end{enumerate}
\end{lemma}
\begin{proof}
The preceding argument gives \textup{(i)}$\Rightarrow$\textup{(ii)}.
For \textup{(ii)}$\Rightarrow$\textup{(iii)}, write $H=g_\#$, and suppose
$A\prec_{C(P)} B$. Take a Scott-closed family
$\mathcal B\subseteq\Cl(X)$ such that $H(B)\subseteq\bigvee\mathcal B$.
For each $p\in B$,
\[
 H(\down p)=c_{g\eta_P(p)}\subseteq H(B)\subseteq\bigvee\mathcal B .
\]
By \textup{(ii)} the first member is $C$-compact in $\Cl(X)$, so it
belongs to $\mathcal B$. Consider now the family
\[
             \mathcal A=\{F\in C(P):H(F)\in\mathcal B\}.
\]
Since $H$ preserves joins, $\mathcal A$ is Scott closed in $C(P)$.
It contains $\down p$ for every $p\in B$, whence
$B=\bigvee_{p\in B}^{C(P)}\down p\subseteq\bigvee\mathcal A$.
Applying $A\prec_{C(P)} B$ gives $A\in\mathcal A$, that is,
$H(A)\in\mathcal B$. This proves $H(A)\prec_{\Cl(X)} H(B)$.
Finally, apply \textup{(iii)} to $c_x\prec c_x$ and use $H(c_x)=c_{gx}$
to obtain \textup{(i)}.
\end{proof}

Notice the two lattices used in the proof. We first tested the images
of principal ideals in $\Cl(X)$. Only after pulling the test family back
could we use approximation in $C(P)$. In particular, if $\star$ denotes
the point of $\SL J$ represented by $J$, then
\[
  c_{g\star}=g_\#J
      =\bigvee_{p\in J}^{\Cl(X)} c_{g\eta_J(p)} .
\]
This determines $g\star$. The lemma explains why this particular join is
again the closure of a \emph{selected} point when the images of all
evaluations are selected. Arbitrary joins need not have this property:
in the power set of $\{0,1\}$ both singletons are $C$-compact, but their
union is not even join-prime.

\subsection{The adjunction}\label{sec:adjunction}

For a Scott-continuous $t:P\to Q$ let $\SL t:\SL P\to\SL Q$ have inverse
image $t^{-1}$. As $(\SL t)\eta_P(p)=\eta_Q(t(p))$, the evaluation test
shows that $\SL t$ belongs to $\LS$. Inverse images respect identities
and reverse composition, so $\SL:\Dcpo\to\LS$ is covariant.

\begin{theorem}[The Scott locale and the selected points]\label{thm:adjunction}
For every dcpo $P$ and every locale $X$ there is a natural bijection
\begin{equation}\label{eq:hom}
 \LS(\SL P,X)\ \cong\ \Dcpo(P,\Sel(X)),\qquad
 g\longmapsto\Sel(g)\circ\eta_P .
\end{equation}
Thus $\SL\dashv\Sel$, with unit $\eta$ and counit given
by~\eqref{eq:counit}.
\end{theorem}
\begin{proof}
For $g$ in $\LS(\SL P,X)$ the composite $\Sel(g)\circ\eta_P$ is Scott
continuous. Conversely, let $f:P\to\Sel(X)$ be Scott continuous.
Following~\eqref{eq:forced}, put
\[
       \widehat f^{\,*}(V)=f^{-1}[V_C]
         =\{p\in P:f(p)^*(V)=1\}\qquad(V\in\Om X).
\]
By Proposition~\ref{prop:seltrace} this is Scott open, and the assignment
preserves arbitrary joins and finite meets. It therefore defines a locale
map $\widehat f:\SL P\to X$. At each evaluation point we have
$\widehat f\eta_P(p)=f(p)$, so Lemma~\ref{lem:evaltest} makes $\widehat f$
an arrow of $\LS$. This also recovers $f$.

Starting instead with $g$,
\eqref{eq:forced} recovers $g^*(V)$ for every $V$, since a Scott open of
$P$ is determined by the elements of $P$ it contains. Nothing here
requires the points of $X$ to distinguish its opens.

Write $\Phi$ for the correspondence in~\eqref{eq:hom}. Given
$t:P'\to P$ in $\Dcpo$ and $k:X\to Y$ in $\LS$, evaluation at $p'\in P'$
gives $\Phi(k\circ g\circ\SL t)=\Sel(k)\circ\Phi(g)\circ t$.
Transposing the identities of $\SL P$ and $\Sel(X)$ yields $\eta_P$
and $\varepsilon_X$, respectively. In particular, the two triangle identities
\begin{equation}\label{eq:triangles}
 \varepsilon_{\SL P}\circ\SL\eta_P=\id_{\SL P},
 \qquad \Sel(\varepsilon_X)\circ\eta_{\Sel(X)}=\id_{\Sel(X)}
\end{equation}
say that testing a Scott open on the evaluation points gives that same open,
and that evaluation at a selected point $x$ is sent back to $x$.
\end{proof}

The connection with the adjunction of Ho and Zhao
\cite[Theorem~6.4]{HZ} is particularly transparent on closed sublocales.
Since $B=\bigvee_{p\in B}^{C(P)}\down p$, the transpose satisfies
\[
              (\widehat f)_\# B=\bigvee_{p\in B}^{\Cl(X)}c_{f(p)} .
\]
In their setting the objects on the lattice side are $C$-prealgebraic
complete lattices and the maps are lower adjoints preserving $\prec$.
Here $X$ is an arbitrary locale. We have used the revised relation and
proved directly, in Lemma~\ref{lem:evaltest}, when the map on closed
sublocales preserves it.

\subsection{When does the adjunction recover the objects?}\label{sec:equivalence}

The unit and counit answer different questions. Starting with $P$, did we
acquire any extra points? Starting with $X$, did we recover exactly its
opens?

\begin{theorem}[Reconstruction]\label{thm:equivalence}
The unit $\eta_P$ is an isomorphism precisely when $P$ is pre-sober.
The counit $\varepsilon_X$ is an isomorphism precisely when the selected
points distinguish the opens of $X$ and every Scott open of $\Sel(X)$ is
the trace of an open of $X$. On these objects the functors restrict to
inverse equivalences
\[
                            \DC\simeq\LC .
\]
\end{theorem}
\begin{proof}
Via point closure, $\eta_P$ is $p\mapsto\down p$ with codomain
$\kappa(C(P))$. Since this is an order embedding, it is an isomorphism
exactly when it is onto. For the counit, the stated conditions are
injectivity and surjectivity of~\eqref{eq:counit}. An isomorphism of
locales induces an isomorphism of their closed-sublocale lattices carrying
point closures to point closures. It therefore preserves and reflects
selection, so that invertibility in $\Loc$ suffices for invertibility in $\LS$.

If $\eta_P$ is invertible, the first identity in~\eqref{eq:triangles}
makes $\varepsilon_{\SL P}$ inverse to $\SL\eta_P$. If $\varepsilon_X$
is invertible, the second makes $\eta_{\Sel(X)}$ inverse to
$\Sel(\varepsilon_X)$. Thus each functor takes the indicated objects to
the other class, and the restricted unit and counit are natural isomorphisms.
\end{proof}

\begin{corollary}\label{cor:soberarrows}
For a pre-sober dcpo $P$, the space $\Sigma P$ is sober if and only if
every locale map $Y\to\SL P$ with $Y\in\LC$ is an arrow of $\LC$.
\end{corollary}
\begin{proof}
If $\Sigma P$ is sober, every point of $\SL P$ is an evaluation point,
hence selected. Conversely, take $Y=\one$, the Scott locale of a singleton.
Every point of $\SL P$ is then selected, and pre-sobriety makes it an
evaluation point.
\end{proof}

There is a useful way to check the second requirement on the counit without
listing all the Scott opens of the recovered order. Put $S=\Sel(X)$ and
define
\[
 \alpha:C(S)\longrightarrow\Cl(X),\quad
       B\longmapsto\bigvee_{x\in B}^{\Cl(X)}c_x,\qquad
 \beta:\Cl(X)\longrightarrow C(S),\quad
       F\longmapsto\{x\in S:c_x\subseteq F\}.
\]
Indeed $\beta(V^c)=S\setminus V_C$ by Proposition~\ref{prop:seltrace}.
Thus $\beta$ is the inverse image of the counit on closed sublocales.
Clearly $\alpha(B)\subseteq F$ if and only if $B\subseteq\beta(F)$.

\begin{proposition}[A continuity test for reconstruction]\label{prop:betatest}
Selected points distinguish opens if and only if $\alpha\beta=\id_{\Cl(X)}$.
Under this hypothesis the following are equivalent:
\begin{enumerate}[label=\textup{(\roman*)}]
\item $X$ is reconstructible;
\item $\beta:\Cl(X)\to C(S)$ is Scott continuous;
\item $\beta$ preserves arbitrary joins;
\item $\beta\alpha=\id_{C(S)}$.
\end{enumerate}
\end{proposition}
\begin{proof}
Distinguishing opens means that $\beta$ is injective. Since
$\beta\alpha\beta=\beta$ by adjunction, this is equivalent to
$\alpha\beta=\id$. If $X$ is reconstructible, $\beta$ is an order
isomorphism, proving \textup{(ii)}. The map $\beta$ preserves finite
joins, including the empty one, by Lemma~\ref{lem:convention}. Every join
is the directed supremum of the finite subjoins, so \textup{(ii)} gives
\textup{(iii)}. Now $\beta(c_x)=\down_S x$; hence \textup{(iii)} gives
\[
            \beta\alpha(B)=\bigvee_{x\in B}^{C(S)}\down_S x=B
            \qquad(B\in C(S)).
\]
The last equality holds because $B$ is itself Scott closed and is the union
of the indicated ideals. Finally \textup{(iv)} and the hypothesis make
$\alpha$ and $\beta$ inverse isomorphisms, proving \textup{(i)}.
\end{proof}

The hypothesis $\alpha\beta=\id$ says exactly that every closed sublocale is
the closed join of its selected point closures. In the terminology
of~\cite{HZ}, this is $C$-prealgebraicity of $\Cl(X)$. Removing the bottom
element from the generators does not change any of these joins.

\begin{example}[The two requirements on the counit]\label{ex:counit}
Return first to the convergent sequence with limit $a$ in
Section~\ref{sec:intro-gluing}. The selected points are the isolated
terms, by \cite[Example~4.4(1)]{HZ}. Their order is an antichain.
Every subset of the terms is open, but the open consisting of all the
terms and the whole space have the same trace. Thus $\varepsilon_X^*$
is onto but not one-to-one.

For $X=\SL J$ the opposite occurs. The evaluations distinguish opens.
Identify $S$ with $\kappa(C(J))$, and put $B=\{\down t:t\in J\}$.
We claim that $B$ is Scott closed in $S$. It is closed under directed
suprema by~\eqref{eq:idealjoin}. To see that it is lower, let
$F\in S$ be contained in $\down t$. If $F$ contains a column top, that
top must be $t$ and $F=\down t$. Otherwise $F$ meets each column in a
bounded initial segment, since it is Scott closed. If two columns met
$F$, separating one nonempty column from the remainder would split $F$
into two proper Scott-closed subsets: each is lower and every directed
subset of either has a greatest element. This contradicts irreducibility.
Thus $F$ is principal, as claimed.

Now $S\setminus B$ is a Scott open containing the point represented by
$J$ and no evaluation point. It cannot be the trace of any Scott open
of $J$. Thus $\varepsilon_X^*$ is one-to-one but not onto.
\end{example}

This last example leaves us with a question. The point represented by
$J$ passes the selection test, although the selected order has acquired
a Scott open which the locale does not supply. Can we recognize selection
by continuity at that individual point? To do so we shall have to specify
carefully which topology to put on the set of all points.

\clearpage
\section{The geometry of selection}\label{sec:geometry}

A point $x$ of a locale $X$ can be described by the opens to which it
answers yes. In Section~\ref{sec:setup} we decided whether to retain $x$
by examining its closure $c_x$ in the lattice of
\emph{all} closed sublocales of $X$. What can a neighbourhood of $c_x$
in this lattice tell us about a neighbourhood of $x$?

\subsection{Three topologies on the same set of points}\label{sec:threetopologies}

Write $T=\Pt(X)$ and $M=\Cl(X)$. We are taking \emph{all} the points
for the moment. The ordinary point topology $\tau$ on $T$ consists of
the sets
\[
             \widetilde V=\{x\in T:x^*(V)=1\}\qquad(V\in\Om X).
\]
These already form a topology since each $x^*$ preserves arbitrary joins
and finite meets. Its specialization order is inclusion of point closures.
We shall study the map
\begin{equation}\label{eq:closuremap}
        c:(T,\tau)\longrightarrow\Sigma M,\qquad x\longmapsto c_x .
\end{equation}
One might ask why we have specified the topology on $T$. After all, $T$
is ordered, and we could equally well have taken its Scott topology.
The following observation explains what we would lose by doing so.

\begin{proposition}\label{prop:three}
The order $T$ is a dcpo. If $\tau_{\mathrm{ind}}$ is the topology on $T$
induced by $c$ from $\Sigma M$, then
\begin{equation}\label{eq:threetopologies}
               \tau\ \subseteq\ \tau_{\mathrm{ind}}\ \subseteq\ \sigma(T).
\end{equation}
\end{proposition}
\begin{proof}
For $V\in\Om X$ consider the family of closed sublocales which meet $V$:
\begin{equation}\label{eq:hit}
 \mathcal D(V)=\{F\in M:F\nsubseteq V^c\}=M\setminus\down_M V^c .
\end{equation}
It is Scott open, being the complement of a principal ideal. Since
$c^{-1}[\mathcal D(V)]=\widetilde V$, we have the first inclusion.

The elements $c_x$ are precisely the nonzero join-primes of $M$,
by~\eqref{eq:point}. Let $D$ be a directed family of such elements and
put $F=\bigvee_M D$. Then $F\ne\bot_M$. If $F\subseteq B\vee C$,
each member of $D$ lies below $B$ or below $C$. Were there a member
not below $B$ and another not below $C$, a common upper bound in $D$
would be below neither. Hence $F\subseteq B$ or $F\subseteq C$.
Thus $F$ too is a point closure. This proves both that $T$ is a dcpo
and that $c$ preserves directed suprema. The second inclusion follows.
\end{proof}

With either of the last two topologies in~\eqref{eq:threetopologies}
as source, $c$ would therefore be continuous everywhere. Our question
is whether, given a Scott-open neighbourhood $\mathcal H$ of $c_x$, we
can find an open $V$ of the \emph{original locale} such that
\begin{equation}\label{eq:ordinarynhood}
             x\in\widetilde V\subseteq c^{-1}[\mathcal H].
\end{equation}
For a first illustration, take the convergent sequence of
Example~\ref{ex:counit}. Its point space is the sequence together with
its limit $a$, since a Hausdorff space is sober. Each $c_x$ is a
singleton. In the lattice of closed sets consider
\[
          \mathcal A=\{\varnothing\}\cup\{\{x\}:x\ne a\}.
\]
This family is Scott closed: it is lower, and a directed subfamily
contains at most one distinct singleton. Its complement $\mathcal H$
is a Scott-open neighbourhood of $\{a\}$. Yet $c^{-1}[\mathcal H]=\{a\}$,
which contains no neighbourhood of $a$. The same family has join the
whole space but omits $\{a\}$. Thus it witnesses both discontinuity
and failure of selection at the limit
(cf.~\cite[Example~4.4(1)]{HZ}).

\subsection{The largest neighbourhood supplied by the locale}\label{sec:largest}

Given $\mathcal H\in\sigma(M)$, how much of $c^{-1}[\mathcal H]$ is
open in the ordinary point topology? Put $\mathcal A=M\setminus\mathcal H$.
We want to exclude every closed sublocale belonging to $\mathcal A$.
The least closed sublocale containing them all is their join. Denote its
open complement by $W_{\mathcal H}$, so that
\[
                  W_{\mathcal H}^{c}=\bigvee_M\mathcal A .
\]
This construction makes sense even when $\mathcal H=M$: the empty join
is the bottom closed sublocale and $W_{\mathcal H}=1_{\Om X}$.

We shall say that $X$ is \emph{spatial} if its points distinguish its
opens. Equivalently, if $V\nleq U$ there is a point answering yes to
$V$ and no to $U$: apply separation to $U\vee V$ and $U$.
Every reconstructible locale is spatial by Theorem~\ref{thm:equivalence}.

\begin{lemma}\label{lem:largest}
For any locale $X$, $W_{\mathcal H}$ is the largest open $V$ for which
$\mathcal D(V)\subseteq\mathcal H$. If $X$ is spatial, then
\begin{equation}\label{eq:interior}
        \operatorname{int}_{\tau} c^{-1}[\mathcal H]
                         =\widetilde{W_{\mathcal H}} .
\end{equation}
\end{lemma}
\begin{proof}
The inclusion $\mathcal D(V)\subseteq\mathcal H$ says that each
$F\in\mathcal A$ is contained in $V^c$. Equivalently,
$W_{\mathcal H}^c\subseteq V^c$, that is, $V\le W_{\mathcal H}$.
In particular $\widetilde{W_{\mathcal H}}\subseteq c^{-1}[\mathcal H]$.

Now suppose $\widetilde V\subseteq c^{-1}[\mathcal H]$.
If $F\nsubseteq V^c$, then $V\nleq F^c$, where $F^c$ is the open
complement of $F$. Spatiality gives a point $y$ in $F$ answering yes to $V$.
Then $c_y\in\mathcal H$ and $c_y\subseteq F$, so $F\in\mathcal H$ by
upperness. Thus $\mathcal D(V)\subseteq\mathcal H$, and the first
assertion gives $V\le W_{\mathcal H}$. This proves~\eqref{eq:interior}.
\end{proof}

We can now read the full beneath relation in terms of neighbourhoods.
For $A,B\in M$ we have
\begin{equation}\label{eq:openbeneath}
 A\prec B\quad\Longleftrightarrow\quad
 \text{for every }\mathcal H\in\sigma(M),\quad
 A\in\mathcal H\ \Longrightarrow\ B\in\mathcal D(W_{\mathcal H}).
\end{equation}
Indeed, the implication on the right is the contrapositive of
$B\subseteq\bigvee_M\mathcal A\Rightarrow A\in\mathcal A$.
At point closures this gives our first main result.

\begin{main}[Selection by continuity]\label{thm:A}
Let $X$ be a spatial locale. For points $x,y$ of $X$,
\[
 c_x\prec c_y
 \quad\Longleftrightarrow\quad
 y\in\operatorname{int}_{\tau}c^{-1}[\mathcal H]
 \quad\text{for every Scott-open neighbourhood $\mathcal H$ of $c_x$.}
\]
In particular,
\[
    \Cont\bigl(c:(T,\tau)\longrightarrow\Sigma M\bigr)=\Sel(X).
\]
\end{main}
\begin{proof}
By Lemma~\ref{lem:largest}, $c_y\in\mathcal D(W_{\mathcal H})$ means
precisely that $y$ belongs to the indicated interior.
Apply~\eqref{eq:openbeneath}. For $y=x$ the left side says that $x$ is
selected, and the right side is continuity at $x$.
\end{proof}

For an arbitrary locale the forward implication still holds: the open
$W_{\mathcal H}$ itself supplies the neighbourhood in~\eqref{eq:ordinarynhood}
at a selected point. Spatiality enters when we pass from a test on points
to a test on all closed sublocales.

The topology on the target matters too. For a spatial locale, identify
$M$ with the closed sets of $T$ by sending $F$ to $\{x:c_x\subseteq F\}$.
This is an order isomorphism: the sets obtained are the complements of
the $\widetilde V$, and spatiality gives order reflection.
The lower Vietoris topology on these closed sets is generated by the
families $\mathcal D(V)$ in~\eqref{eq:hit}. Each has open inverse image
$\widetilde V$. With that topology on the target, every point would again
be a continuity point.

\subsection{Which principal ideals does a neighbourhood contain?}\label{sec:principaltest}

Take $X=\SL P$ for a dcpo $P$. The evaluations distinguish Scott opens,
so $X$ is spatial. By Section~\ref{sec:answers} its point space is
the sobrification $(\Sigma P)^s$. Write $P^s=\Irr(\Sigma P)$ for the set
of nonempty irreducible Scott-closed sets. Under the identification
$x\mapsto c_x=F$, the ordinary point topology is the topology $\tau_s$
whose opens are
\[
           \Diamond U=\{F\in P^s:F\cap U\ne\varnothing\}
                      \qquad(U\in\sigma(P)).
\]
In particular $\down p\in\Diamond U$ if and only if $p\in U$.
The map~\eqref{eq:closuremap} now has the form
\[
       \iota_P:(P^s,\tau_s)\longrightarrow\Sigma C(P),\qquad F\longmapsto F .
\]
On the left, testing $F$ means asking whether it meets an open of $P$.
On the right, we may use any Scott-open family in the whole lattice.

For a Scott-open $\mathcal H\subseteq C(P)$, we can compute the open
$W_{\mathcal H}$ just by asking which principal ideals lie in $\mathcal H$.
Indeed, $\mathcal A=C(P)\setminus\mathcal H$ is Scott closed, so its join
is its union by Section~\ref{sec:evaltest}. Lowerness gives
$p\in\bigcup\mathcal A$ if and only if $\down p\in\mathcal A$. Thus
\begin{equation}\label{eq:principalinterior}
 W_{\mathcal H}=\{p\in P:\down p\in\mathcal H\},\qquad
 \operatorname{int}_{\tau_s}(\mathcal H\cap P^s)=\Diamond W_{\mathcal H}.
\end{equation}
We can also see the maximality directly. If $G$ meets $W_{\mathcal H}$
at $p$, then $\down p\in\mathcal H$ and $\down p\subseteq G$, whence
$G\in\mathcal H$. Conversely, if $\Diamond U\subseteq\mathcal H\cap P^s$,
testing on $\down p$ for each $p\in U$ gives $U\subseteq W_{\mathcal H}$.

\begin{corollary}\label{cor:principaltest}
For any $A,B\in C(P)$,
\begin{equation}\label{eq:principalclosure}
       A\prec B\quad\Longleftrightarrow\quad
       A\in\cl_{\Sigma C(P)}\{\down p:p\in B\}.
\end{equation}
For $F\in P^s$ the following are equivalent:
\begin{enumerate}[label=\textup{(\roman*)}]
\item $F$ is selected, i.e., $F\in\kappa(C(P))$;
\item $\iota_P$ is continuous at $F$;
\item every Scott-open neighbourhood of $F$ in $C(P)$ contains
$\down p$ for some $p\in F$.
\end{enumerate}
Consequently $\Cont(\iota_P)=\kappa(C(P))$, and $P$ is pre-sober if and
only if this set consists precisely of the principal ideals of $P$.
\end{corollary}
\begin{proof}
In~\eqref{eq:openbeneath}, $B\in\mathcal D(W_{\mathcal H})$ now says
$B\cap W_{\mathcal H}\ne\varnothing$. By~\eqref{eq:principalinterior}
this is exactly the neighbourhood test for the closure
in~\eqref{eq:principalclosure}. Taking $A=B=F$ and applying
Theorem~\ref{thm:A} proves the equivalences. The last assertion is the
definition of pre-sobriety.
\end{proof}

In~\eqref{eq:principalclosure} we take the closure of a \emph{set of ideals}
in $C(P)$, not the closure of their union in $P$. For instance, take the
two-element antichain $P=\{p,q\}$ and $B=P$. The union of the two ideals
is $B$, whereas their Scott closure in the finite lattice $C(P)$ consists
of $\varnothing,\{p\},\{q\}$. Thus $B\not\prec B$. At the other extreme,
if $B=\varnothing$, the closure on the right is empty, precisely as
required by our convention on the empty test.

The requirement $p\in F$ is essential. If a single $\mathcal H$ containing
$F$ misses every such $\down p$, each neighbourhood $\Diamond U$ of $F$
contains a point outside $\mathcal H$: take $\down p$ for any $p\in F\cap U$.
Thus the original points themselves witness the discontinuity.

\subsection{Johnstone and Isbell revisited}\label{sec:contrast}

We now have a single question to ask of our two examples. Given an extra
point $F$, can a Scott-open neighbourhood of $F$ in $C(P)$ avoid all
the principal ideals generated by elements of $F$? The contrasting
$C$-compactness results are due to Ho and Zhao
\cite[Theorem~5.2 and Remark~5.3]{HZ}. Let us see what happens to the
neighbourhoods.

\begin{example}[Johnstone's extra point]\label{ex:johnstonegeometry}
Recall from Section~\ref{sec:intro-C-selection} the strips $E_n$ of
finite levels at most $n$, and write $t_n=(n,\infty)$. We have
\[
        E_n\subseteq\down t_n,\qquad
        E_1\subseteq E_2\subseteq\cdots,\qquad
        \bigvee_n^{C(J)} E_n=J .
\]
If a Scott open $\mathcal H$ contains $J$, it contains some $E_n$ and
hence $\down t_n$. Thus $t_n\in W_{\mathcal H}$, and
$J\in\Diamond W_{\mathcal H}\subseteq\mathcal H\cap J^s$
by~\eqref{eq:principalinterior}. This proves continuity at the extra point.

In fact $J$ is the only nonprincipal point of $J^s$
\cite{Johnstone81,ZhaoJ}. To recall why, a proper irreducible closed
$F$ contains only finitely many column tops. Otherwise their indices
would be unbounded, forcing every finite level into $F$ and then every
column top. Cover $F$ by the principal ideals of these finitely many
tops and the part of $F$ in the remaining columns. This last part is
closed: it is lower and a directed subset lies in one column of bounded
height. If any top is present, irreducibility forces $F$ to be one of
the indicated ideals. If none is present, the argument of
Example~\ref{ex:counit} puts $F$ in a single column, again making it principal.

Thus $\iota_J$ is continuous everywhere. Yet $\{J\}$ is Scott open in
$J^s$: a directed family of principal ideals has a principal supremum
by~\eqref{eq:idealjoin}. No $\Diamond U$ containing $J$ can omit all
principal ideals. Hence
\[
                   \tau_s=\tau_{\mathrm{ind}}\subsetneq\sigma(J^s).
\]
The strips explain the difference. They form a directed family in $C(J)$
but none is a point of $J^s$: splitting off one column shows that each
strip is reducible.
\end{example}

\begin{example}[Isbell's extra points]\label{ex:isbellgeometry}
Let $L$ be any complete lattice and $F\in L^s$ nonprincipal.
The map $s:C(L)\to L$, $s(A)=\bigvee_L A$, is left adjoint to
$x\mapsto\down x$, hence Scott continuous. Consider the Scott open
\[
              \mathcal H_F=s^{-1}[L\setminus F]
                  =\{A\in C(L):\bigvee_L A\notin F\}.
\]
It contains $F$, since $\bigvee_L F\in F$ would make $F$ principal.
Of course $\mathcal H_F$ contains a principal ideal: like every nonempty
Scott open of $C(L)$ it contains $L=\down\top_L$. But $s(\down p)=p$,
so $W_{\mathcal H_F}=L\setminus F$. Thus it contains no principal ideal
generated by a point \emph{of $F$}. By Corollary~\ref{cor:principaltest}
$\iota_L$ is discontinuous at $F$.
For Isbell's lattice $I$ such points exist \cite{Isbell82}, whence
\[
             \tau_s\subsetneq\tau_{\mathrm{ind}}\subseteq\sigma(I^s).
\]
\end{example}

Thus pre-sobriety says that \emph{only} the original points are
continuity points. Global continuity says that \emph{all} the points
are continuity points. Together these two assertions say exactly that
$\Sigma P$ is sober. Johnstone and Isbell show why neither assertion
alone suffices.

A Scott open $U$ of $P$ tells us whether an irreducible $F$ meets $U$.
If it does, can we decide whether $F$ is selected by examining $F\cap U$
inside $U$? If it does not, can we make the decision inside the closed
complement? These are the two questions to which we turn next.

\clearpage
\section{Localization}\label{sec:localization}

Let us begin with a point we know well. In the Sierpi\'nski space the
closure of $1$ is $\{0,1\}$. In the open subspace $\{1\}$ its closure
is just $\{1\}$. Thus even when we know which point we are following,
the closed set on which we test $C$-compactness changes. So does the
lattice in which we make the test.

Suppose that an irreducible closed set $F$ in a space $X$ meets an
open set $U$. We can recover $F$ from $F\cap U$. Indeed,
\[
           F\subseteq\cl(F\cap U)\cup(X\setminus U)
           \quad\Longrightarrow\quad F=\cl(F\cap U),
\]
since the second closed set does not contain $F$. Can we also recover
the outcome of the test? We shall see that we can, even for the
two-variable relation $\prec$.

\subsection{Restriction and closure}\label{sec:restriction}

Let $u$ be an open of a locale $X$. Write $j:U\hookrightarrow X$ for
the corresponding open sublocale and $i:Z\hookrightarrow X$ for its
closed complement. An open of $U$ is an open of $X$ below $u$. To
represent an open of $Z$, we take an open of $X$ and adjoin $u$ to it:
this does not alter its restriction to $Z$. In symbols
\cite[\S5.5]{PP},
\begin{equation}\label{eq:pieceopens}
 \begin{aligned}
 \Om U&=\down u, &j^*(v)&=v\wedge u,\\
 \Om Z&=\up u,   &i^*(v)&=v\vee u .
 \end{aligned}
\end{equation}
In particular the bottom open of $Z$ is represented by $u$.

Put $M=\Cl(X)$, $N=\Cl(U)$ and $K=\Cl(Z)$. By complementation,
$K$ identifies with $\down_M Z$, and $i_\#$ is simply inclusion.
For the open piece write
\[
  \ell=j_\#:N\longrightarrow M,\qquad r=j^{-1}:M\longrightarrow N .
\]
Thus $\ell$ takes the closure in $X$ and $r$ restricts to $U$.
By~\eqref{eq:closedimage}, $\ell\dashv r$. To calculate $r$, let $D$ be
closed in $U$. The open complement of $D$ in $U$ is represented by some
$v\le u$. Taking the complement of this same $v$ in $X$ identifies
$N$ with $\up_M Z$. Under this identification restriction takes the form
\[
        r(F)=(F^c\wedge u)^c=F\vee Z .
\]
Hence $r$ is onto and preserves
arbitrary joins, including the empty join since $\bot_N$ is represented
by $Z$. We obtain
\begin{equation}\label{eq:localadj}
        r\ell=\id_N,\qquad \ell r(F)\subseteq F,\qquad
        \ell r(F)\vee Z=F\vee Z .
\end{equation}
Indeed, for $D=r(F)$ the unit gives $D\subseteq r\ell D$, and the
counit gives $r\ell D\subseteq r(F)=D$. The last equality expresses
$r\ell r=r$.

It is useful to distinguish the two ways in which we have just put
a closed part of $U$ back into $X$. In a space, $D\in N$ is represented
in $\up_M Z$ by $D\cup Z$, the \emph{largest} closed extension of $D$.
Its closure $\ell D$ is the \emph{least} such extension. It is the latter
that follows a point: $\ell c_x=c_{jx}$.

For instance, take the convergent sequence with limit $a$ and let
$U$ consist of the isolated terms. Every $D\subseteq U$ is closed in
$U$. The largest extension always adds $a$. The least extension adds
$a$ precisely when $D$ is infinite, since every neighbourhood of $a$
contains all but finitely many terms. Thus for an individual term $n$
the two extensions are $\{n,a\}$ and $\{n\}$, whereas for $U$ itself
they agree. We shall return to this distinction when we glue the pieces.

\newpage
\subsection{Localizing the beneath relation}\label{sec:localbeneath}

Which Scott-closed families can we use to test a pair of closed
sublocales after passing to a piece? For the open piece we may even
leave the second argument in $X$.
For the closed piece we shall use just the first of the two requirements
for reconstruction in Theorem~\ref{thm:equivalence}.

\begin{main}[Open and closed localization]\label{thm:B}
For every locale $X$ and all $D,E\in N$,
\begin{equation}\label{eq:localopen}
                D\prec_N E\quad\Longleftrightarrow\quad
                \ell D\prec_M\ell E .
\end{equation}
More generally, for $D\ne\bot_N$ and $F\in M$,
\begin{equation}\label{eq:mixedbeneath}
                \ell D\prec_M F\quad\Longleftrightarrow\quad D\prec_N r(F).
\end{equation}
If the selected points of $X$ distinguish its opens, then for all
$A,B\in K$, viewed also as closed sublocales of $X$,
\begin{equation}\label{eq:localclosed}
                A\prec_K B\quad\Longleftrightarrow\quad A\prec_M B .
\end{equation}
\end{main}
\begin{proof}
\emph{The open piece.} Suppose $D\prec_N r(F)$ and
$F\subseteq\bigvee_M\mathcal T$ for a Scott-closed family $\mathcal T$
in $M$. The maps $\ell$ and $r$ preserve joins and are Scott continuous.
Moreover,
\[
           \ell^{-1}[\mathcal T]=r[\mathcal T].
\]
Indeed $\ell r(G)\subseteq G$ gives one inclusion by lowerness, and
$r\ell=\id_N$ gives the other. Thus $r[\mathcal T]$ is Scott closed and
its join contains $r(F)$. Hence $D\in r[\mathcal T]$, or equivalently
$\ell D\in\mathcal T$. This proves $\ell D\prec_M F$, including when
$D=\bot_N$.

Conversely, suppose $\ell D\prec_M F$ and let $\mathcal B$ be Scott
closed in $N$ with $r(F)\subseteq\bigvee_N\mathcal B$. Put
\[
           \mathcal T=r^{-1}[\mathcal B]\cup\down_M Z .
\]
This family is Scott closed, being a finite union of Scott-closed sets.
It contains $\ell[\mathcal B]$ since $r\ell=\id_N$, and also contains $Z$.
Its join therefore contains $\ell r(F)\vee Z$, hence $F$ by~\eqref{eq:localadj}.
So $\ell D\in\mathcal T$. If $D\ne\bot_N$, then $\ell D\nsubseteq Z$
since $r\ell D=D$ and $r(Z)=\bot_N$. Thus $D\in\mathcal B$, proving
\eqref{eq:mixedbeneath}. Taking $F=\ell E$ gives~\eqref{eq:localopen}
for $D\ne\bot_N$. For $D=\bot_N$ both sides of~\eqref{eq:localopen}
say $E\ne\bot_N$: the bottom is beneath precisely the nonbottom elements
by the empty test, and $\ell$ preserves and reflects bottom.

\emph{The closed piece.} Every Scott-closed family in $K=\down_M Z$
is Scott closed in $M$ and has the same join there. Thus $A\prec_M B$
implies $A\prec_K B$. For the converse we claim that for every
Scott-closed $\mathcal T$ in $M$,
\begin{equation}\label{eq:closedfamily}
           Z\cap\bigvee_M\mathcal T=\bigvee_K(\mathcal T\cap K).
\end{equation}
The right side is contained in the left. By Proposition~\ref{prop:betatest}
the left side is the join of the selected point closures it contains.
Each such closure lies in $K$ and, by $C$-compactness, in $\mathcal T$.
This proves the claim. If $B\subseteq\bigvee_M\mathcal T$, then
$B\subseteq\bigvee_K(\mathcal T\cap K)$. Apply $A\prec_K B$ to the
Scott-closed family $\mathcal T\cap K$ to get $A\in\mathcal T$.
\end{proof}

The preservation argument uses the adjoint principle of Ho and Zhao
\cite[Lemma~6.2]{HZ}. The restriction on $D$ in~\eqref{eq:mixedbeneath}
matters. Take $D=\bot_N$ and $\bot_M\ne F\subseteq Z$. Then
$\ell D\prec_M F$, whereas $D\not\prec_N r(F)$ since $r(F)=\bot_N$.

Notice why~\eqref{eq:closedfamily} specifies
\emph{Scott-closed families}. Adjoin to $\mathbb N\cup\{\infty\}$ a point
$z<\infty$ incomparable with every natural number. In this dcpo
$Z=\{z\}$ is Scott closed. The ideals $\down n$ all miss $Z$, but their
join contains $\infty$ and hence $z$. Thus intersection with $Z$ need
not preserve even directed joins.

\newpage
\subsection{Which points do we recover on the pieces?}\label{sec:scottpieces}

We first settle a topology question that arises twice: for the original
order and for the order of its selected points.

\begin{lemma}\label{lem:piecetopologies}
A Scott-open subset of a dcpo and its closed complement are dcpos with
inherited directed suprema. On both, the intrinsic Scott topology
agrees with the subspace topology.
\end{lemma}
\begin{proof}
Upperness gives the assertion on suprema for the open part, and Scott
closedness gives it for the other. Hence ambient opens restrict to Scott
opens. Conversely, a Scott-closed set in the closed part is lower in
the whole dcpo since the closed part is lower. It is also closed under
directed suprema there, so is closed in the whole dcpo. For the open
part $U$, let $V$ be intrinsically Scott open in $U$. It is upper in the
whole dcpo. If a directed set has supremum in $V$, it meets $U$. Its
intersection with $U$ is directed and cofinal: given any member of the
directed set, take a common upper bound in the set with a member already
in $U$. The intersection therefore has the same supremum, so it meets
$V$. In particular $V$ itself is Scott open in the whole dcpo.
\end{proof}

\begin{corollary}[Localization in a Scott space]\label{cor:decomp}
Let $U$ be Scott open in a dcpo $P$ and $Z=P\setminus U$. Then
\begin{equation}\label{eq:decomp}
 \kappa(C(P))=\kappa(C(Z))\ \dot\cup\
            \{\cl_{\Sigma P}D:D\in\kappa(C(U))\}.
\end{equation}
The two embeddings identify the intrinsic Scott spaces of the selected
orders with a closed and an open subspace, respectively. On the second
part the inverse is $F\mapsto F\cap U$. Moreover,
\begin{equation}\label{eq:presoberlocal}
 P\text{ is pre-sober}\quad\Longleftrightarrow\quad
 U\text{ and }Z\text{ are pre-sober}.
\end{equation}
\end{corollary}
\begin{proof}
By the lemma the pieces of $\SL P$ are $\SL U$ and $\SL Z$. Indeed
an open of $Z$ is represented by adjoining $U$ to it, and every open of
$U$ is already open in $P$, just as in~\eqref{eq:pieceopens}. Here
$\ell D=\cl_{\Sigma P}D$ and $r(F)=F\cap U$. Evaluations are selected
and distinguish opens, so both parts of Theorem~\ref{thm:B} apply.
On the diagonal they say
\[
 \begin{aligned}
 D\in\kappa(C(U))&\iff \cl_{\Sigma P}D\in\kappa(C(P))
                                &&(D\in C(U)),\\
 B\in\kappa(C(Z))&\iff B\in\kappa(C(P)) &&(B\in C(Z)).
 \end{aligned}
\]
Every selected $F$ meeting $U$ is irreducible, so $F=\ell r(F)$ by
the opening observation. Every other selected $F$ lies in $C(Z)$.
This gives~\eqref{eq:decomp}; the images are disjoint since selected
sets are nonempty and $r\ell=\id$.

The open image is the trace $U_C$ of Proposition~\ref{prop:seltrace}.
Both embeddings reflect order, so the topology assertion follows by
applying Lemma~\ref{lem:piecetopologies} to $\kappa(C(P))$. Finally
\[
  \down_Z z=\down_P z\quad(z\in Z),\qquad
  \ell(\down_U x)=\down_P x\quad(x\in U).
\]
The second equality holds because the closure contains $x$ and is
contained in $\down_P x$. An ideal $\down_P p$ meets $U$ exactly when
$p\in U$, so principal ideals correspond in both directions. This
proves~\eqref{eq:presoberlocal}, including empty pieces.
\end{proof}

In the language of Theorem~\ref{thm:A}, if $F\in P^s$ meets $U$, then
$\iota_P$ is continuous at $F$ precisely when $\iota_U$ is continuous
at $F\cap U$. Indeed $F\cap U$ is irreducible in $U$: two opens of $U$
meeting it are opens of $P$ meeting $F$, and their intersection meets
$F$ inside $U$. If $F\subseteq Z$, it remains irreducible in $Z$ and
the corresponding test is continuity of $\iota_Z$ at $F$.

One must take the right piece. In the three-element poset with
$z_1,z_2$ incomparable below $x$, put $U=\{x\}$. The selected closed
set $\down x$ restricts to the selected singleton in $U$. Its intersection
with $Z$, however, is the whole two-element antichain, which is not
even irreducible.

\newpage
\subsection{A local test using common upper bounds}\label{sec:localbounds}

Suppose that $P=\bigcup_{\lambda}U_\lambda$ is any Scott-open cover.
No one member need contain a given selected closed set $F$. It suffices,
however, that one member \emph{meet} it.

\begin{corollary}\label{cor:opensob}
A dcpo is pre-sober if and only if every member of a given Scott-open
cover is pre-sober in its inherited order.
\end{corollary}
\begin{proof}
Necessity follows from~\eqref{eq:presoberlocal}. Conversely, let
$F\in\kappa(C(P))$. Since $F$ is nonempty, some $U_\lambda$ meets it.
By Corollary~\ref{cor:decomp},
$F\cap U_\lambda$ is selected there, hence principal by hypothesis.
Taking its closure in $P$ recovers $F$ and preserves principality.
\end{proof}

We apply the property-$M$ argument of He and Xu
\cite[Lemma~4.2 and Theorem~4.5]{HX14} on each member of the cover.
We give the argument to indicate just which finite sets are needed.
Write $\up H=\bigcup_{h\in H}\up h$; in particular $\up\varnothing=\varnothing$.

\begin{proposition}\label{prop:localbounds}
Suppose every point of a dcpo $P$ has a Scott-open neighbourhood $U$
such that, for all $x,y\in U$, the common upper bounds of $x,y$ form
a finitely generated upper set. Then $P$ is pre-sober.
\end{proposition}
\begin{proof}
Work in one such $U$. For every nonempty finite $E\subseteq U$ we have
$\bigcap_{x\in E}\up x=\up H_E$ for a finite set $H_E$. Indeed,
$\up H_E\cap\up y$ is the union of $\up h\cap\up y$ over $h\in H_E$,
giving the induction step. We need no condition on the upper bounds
of the empty set.

For $F\in C(U)$ consider the lower family
\[
       \mathcal B_F=\{B\in C(U): B\subseteq\down p
                                    \text{ for some }p\in F\}.
\]
It contains $\down p$ for each $p\in F$. If $F$ is selected,
\eqref{eq:principalclosure} puts $F$ in the Scott closure of this
family. Thus if $\mathcal B_F$ is Scott closed, $F$ has an upper bound
$p$ in $F$ itself, giving $F=\down p$.

Let $\mathcal E\subseteq\mathcal B_F$ be directed and set
$A=\bigcup\mathcal E$. If $A$ is empty, the join is already in
$\mathcal B_F$. Otherwise each nonempty finite $E\subseteq A$ lies
in one member of $\mathcal E$, so has an upper bound in $F$. By
lowerness of $F$, $G_E=H_E\cap F$ is nonempty. For any two such sets
of constraints,
\[
                 G_{E\cup E'}\subseteq\up G_E\cap\up G_{E'} .
\]
Indeed, a member of $G_{E\cup E'}$ bounds $E$ and hence lies above a
generator in $H_E$, necessarily in $F$; similarly for $E'$.
By Rudin's lemma \cite[Corollary~3.5]{HK} a directed subset of
$\bigcup_E G_E$ meets every $G_E$. Its supremum $p$ lies in $F$ by
Scott closedness. For each $a\in A$ this directed set meets $G_{\{a\}}$,
so $a\le p$. Since $\down p$ is Scott closed,
$\bigvee_{C(U)}\mathcal E\subseteq\down p$, proving Scott closedness.
Corollary~\ref{cor:opensob} now gives the result.
\end{proof}

\begin{example}\label{ex:localscope}
Let $P$ consist of elements $a_i,b_n$ for positive integers $i,n$, with the only
strict comparisons $a_i<b_n$ when $i\le n$. Every directed set has
a greatest element, so every upper set is Scott open. The sets
$\up a_i$ cover, and within each the common upper bounds of a pair
form a principal upper set or the empty set. Yet the common upper
bounds of $a_1,a_2$ are the infinitely many incomparable $b_n$ with
$n\ge2$. The distinction is that no member of the cover contains both
$a_1$ and $a_2$. In fact the global family $\mathcal B_P$ is not Scott
closed: it contains $\{a_1,\ldots,a_n\}$ for every $n$, with bound $b_n$,
but their increasing union is closed and has no upper bound.

The local condition is not necessary either. Adjoin a new bottom to $P$.
The only open neighbourhood of the bottom is the entire dcpo, where
the pair $a_1,a_2$ still fails the test. Yet all upper sets remain open,
so an irreducible closed set is directed (use the principal upper sets
of two of its members). It therefore has a greatest element and is principal.
\end{example}

\newpage
\subsection{The two fibres and the order between them}\label{sec:fibres}

We return to the locale $X$. By Proposition~\ref{prop:probes}, the open
$u$ is a map $\chi_u:X\to\Si$. Its two fibres in $\Loc$ are $U$ and $Z$.
Do they remain the fibres when we require maps to preserve selection?
\[
\begin{array}{ccccc}
 U&\xrightarrow{\ j\ }&X&\xleftarrow{\ i\ }&Z\\[-2pt]
 \big\downarrow&&\big\downarrow\rlap{$\scriptstyle\,\chi_u$}&&\big\downarrow\\[-2pt]
 \one&\xrightarrow{\ i_1\ }&\Si&\xleftarrow{\ i_0\ }&\one
\end{array}
\]

\begin{proposition}\label{prop:fibres}
The left square is a pullback in $\LS$ for every $X$. If the selected
points of $X$ distinguish opens, the right square is also a pullback in $\LS$.
Under this hypothesis
\begin{equation}\label{eq:fibres}
           \Sel(X)=i[\Sel(Z)]\ \dot\cup\ j[\Sel(U)].
\end{equation}
The two embeddings give the closed and open parts with their intrinsic
Scott topologies. If $X$ is reconstructible, both pullbacks hold in $\LC$.
\end{proposition}
\begin{proof}
A locale map $g:Y\to X$ factors through $j$ exactly when $g^*(u)=1$,
and through $i$ exactly when $g^*(u)=0$. In each case restrict $g^*$ to
the appropriate interval in~\eqref{eq:pieceopens}; the condition ensures
preservation of the relative top or bottom, and surjectivity of the
quotient gives uniqueness. These are precisely the endpoint conditions
$\chi_u g=i_1\,!$ and $\chi_u g=i_0\,!$, where $!:Y\to\one$ is unique.

Since $j_\#c_x=c_{jx}$, Theorem~\ref{thm:B} says that $j$ preserves and
reflects selection, and likewise for $i$ under the stated hypothesis.
Thus a factor of a map in $\LS$ still preserves selection. This proves
the pullback assertions in $\LS$ and, on taking $Y=\one$, the partition.
The inclusions induce order embeddings since every open of either piece
extends to $X$. In particular, for every $X$, evaluation gives
\[
        j[\Sel(U)]=u_C,\qquad
        \{x\in\Sel(U):jx\in v_C\}=(j^*v)_C \quad(v\in\Om X).
\]
The topology assertion follows from Lemma~\ref{lem:piecetopologies}.

Finally if $X\in\LC$, identify it with
$\SL(\Sel(X))$ by the counit. The order $\Sel(X)$ is pre-sober, so
Corollary~\ref{cor:decomp} makes both pieces pre-sober as orders. Their
Scott locales are the two fibres and belong to $\LC$ by
Theorem~\ref{thm:equivalence}. Fullness in $\LS$ gives the result.
\end{proof}

The closed inclusion need not preserve selection in general. The limit
of the convergent sequence in Section~\ref{sec:threetopologies} is selected
in its singleton closed fibre, but not in the sequence.

\begin{corollary}\label{cor:separatepieces}
Suppose the selected points of each of $U$ and $Z$ distinguish the
opens of their own piece. Then the selected points of $X$ distinguish
its opens if and only if $i$ preserves selection.
\end{corollary}
\begin{proof}
Necessity follows from Proposition~\ref{prop:fibres}. Conversely, $j$
always preserves selection. If $i$ does too, two opens $v,w$ agreeing on
the selected points of $X$ agree on all selected points of each piece.
Thus $v\wedge u=w\wedge u$ and $v\vee u=w\vee u$. By distributivity,
$v=v\wedge(w\vee u)=(v\wedge w)\vee(w\wedge u)\le w$, and symmetrically
$w\le v$.
\end{proof}

Even when~\eqref{eq:fibres} holds, the two orders cannot simply be placed
side by side. For $z\in\Sel(Z)$ and $x\in\Sel(U)$ the open $u$ rules out
$jx\le iz$. In the other direction, by~\eqref{eq:trace},
\begin{equation}\label{eq:cross}
     iz\le jx\quad\Longleftrightarrow\quad i_\#c_z\subseteq j_\#c_x
          \quad\Longleftrightarrow\quad c_z\subseteq T_X(c_x).
\end{equation}
The last equivalence is $i_\#\dashv i^{-1}$ applied to $j_\#c_x$.
In the Sierpi\'nski example this puts $0$ back below $1$. Thus the
traces of point closures tell us exactly how to order the two pieces.
When do they also tell us how to recover all the opens?

\clearpage
\section{Admissible Artin gluing}\label{sec:gluing}

Let us put ourselves in the position of someone who is given just the
two pieces $U,Z$ and the order between their points. Suppose that a
closed part $F$ of $U$ is to be extended to the whole space. If we
include a point of $F$, we must include every point of $Z$ below it.
We must also close up in $Z$ the set of points so obtained. Is there
anything else we have to include?

\subsection{Which closed pieces fit together?}\label{sec:closedpairs}

Keep the inclusions $j:U\hookrightarrow X$ and $i:Z\hookrightarrow X$
of Section~\ref{sec:restriction}. We first use the whole locale $X$ to
answer the question. Recall from~\eqref{eq:trace} that the \emph{trace}
of the closure of $F$ is
\[
 T_X:\Cl(U)\longrightarrow\Cl(Z),\qquad
 T_X(F)=i^{-1}j_\#F=Z\cap\ell F .
\]
It preserves finite joins, including the empty join. Indeed $\ell$
preserves all joins and restriction preserves finite closed unions.
Here is the usual Artin gluing calculation
\cite{Niefield,FM}, written in terms of closed sublocales.

\begin{lemma}\label{lem:pairs}
Restriction gives an order isomorphism
\begin{equation}\label{eq:pairs}
 \Cl(X)\ \cong\
 \{(F,B)\in\Cl(U)\times\Cl(Z):T_X(F)\subseteq B\},
\end{equation}
where the order on the right is componentwise. The pair belonging to
$H$ is $(j^{-1}H,i^{-1}H)$.
\end{lemma}
\begin{proof}
A closed sublocale with restrictions $F,B$ contains $\ell F$ and
therefore $T_X(F)\subseteq B$. Conversely, if this inclusion holds, put
$H=\ell F\vee i_\#B$. Its restriction to $U$ is $F$ since $r\ell F=F$
and $i_\#B$ misses $U$. Its restriction to $Z$ is $T_X(F)\vee B=B$.
The restrictions determine $H$: on taking complements they specify
both $v\wedge u$ and $v\vee u$ for $v=H^c$, which determine $v$ by
distributivity. Both constructions are monotone.
\end{proof}

We may also start with two locales and \emph{prescribe} the trace.
Let $T:\Cl(U)\to\Cl(Z)$ preserve finite joins, including bottom. The
pairs in~\eqref{eq:pairs} with $T$ in place of $T_X$ are closed under
arbitrary intersections by monotonicity and under finite joins by
hypothesis. These operations are componentwise, so their opposite
order is a frame. Denote the resulting locale by $X_T$. The pair
$(\bot,Z)$ is closed, with open complement designated as the open
piece. Pairs below $(\bot,Z)$ are precisely $(\bot,B)$, and those above
it are $(F,Z)$. The interval descriptions of Section~\ref{sec:restriction}
therefore recover $Z$ and $U$, respectively. The two restrictions of
$(F,B)$ are its coordinates, and the least pair over $F$ is $(F,T(F))$.
Thus the trace of $X_T$ is exactly $T$.

For later use, write $F=\bigvee_\lambda F_\lambda$. The least upper
bound of a family of closed pairs is
\begin{equation}\label{eq:pairjoin}
       \bigvee_\lambda(F_\lambda,B_\lambda)
           =\left(F,\ T(F)\vee\bigvee_\lambda B_\lambda\right).
\end{equation}
Indeed, every upper bound must contain the indicated addition in $Z$.
This is where a join can cease to be componentwise. In the convergent
sequence, for instance, take the pairs $(\{n\},\varnothing)$, one for
each term. The join of their second coordinates is empty. The second
coordinate of their join is $\{a\}$.

\newpage
\subsection{What does the order require?}\label{sec:orderpairs}

From now on suppose that $U$ and $Z$ are reconstructible. Put
\[
           D=\Sel(U),\qquad A=\Sel(Z),\qquad
           P_X=i[A]\ \dot\cup\ j[D]\ \subseteq\Pt(X).
\]
Give $P_X$ the order inherited from the ordinary points of $X$. It would
be premature to replace $P_X$ by $\Sel(X)$: we do not yet know whether
$i$ preserves selection. We identify $A,D$ with their images when no
confusion can arise. Their orders are unchanged since every open of
either piece extends to $X$.

Write $\beta_U:\Cl(U)\to C(D)$ and $\beta_Z:\Cl(Z)\to C(A)$ for
the isomorphisms of Proposition~\ref{prop:betatest}. Thus $\beta_U(F)$
consists of the selected points $x$ of $U$ lying in $F$. For each $x\in D$
the section of $A$ below it is
\begin{equation}\label{eq:sectionrho}
       \rho_X(x)=\{z\in A:iz\le jx\}=\beta_Z(T_X(c_x)),
\end{equation}
by~\eqref{eq:cross}. In particular this section is Scott closed in $A$.
There are no comparisons in the opposite direction.

\begin{lemma}\label{lem:orderpairs}
The order $P_X$ is a pre-sober dcpo. Its closed part $A$ and open part
$D$ carry their intrinsic Scott topologies as subspaces of $\Sigma P_X$.
For $F\in\Cl(U)$ put
\begin{equation}\label{eq:sharpclosed}
 T_X^\sharp(F)=
    \bigvee_{x\in\beta_U(F)}^{\Cl(Z)} T_X(c_x).
\end{equation}
Then $j[\beta_U(F)]\cup i[\beta_Z(B)]$ is Scott closed in $P_X$ if and
only if $T_X^\sharp(F)\subseteq B$. Every Scott-closed subset of $P_X$
arises from precisely one such pair.
\end{lemma}
\begin{proof}
Let $E$ be directed in $P_X$. If $E\subseteq A$, its supremum in $A$
is still its supremum in $P_X$. Indeed, an upper bound $x$ in $D$ gives
$E\subseteq\rho_X(x)$, so $\sup_A E\in\rho_X(x)$. If $E$ meets $D$,
then $E\cap D$ is directed and cofinal in $E$ since $D$ is upper.
Every upper bound lies in $D$, so $\sup_D(E\cap D)$ is the required
supremum. This proves directed completeness and shows that $A$ is
Scott closed and $D$ Scott open. Apply Lemma~\ref{lem:piecetopologies}.
Both orders are pre-sober by Theorem~\ref{thm:equivalence}, so
Corollary~\ref{cor:decomp} makes $P_X$ pre-sober.

A Scott-closed subset restricts to Scott-closed parts on $D$ and $A$,
giving a unique pair $F,B$. Conversely, for any such parts, the preceding
calculation already gives closure under directed suprema. What remains
is lowerness across the two pieces. This asks exactly that
\[
           \rho_X(x)\subseteq\beta_Z(B)
                  \qquad\text{for every }x\in\beta_U(F).
\]
Since $\beta_Z$ reflects inclusion, this says $T_X(c_x)\subseteq B$
for each such $x$, as required.
\end{proof}

To see precisely where closure enters, apply the order isomorphism
$\beta_Z$ to~\eqref{eq:sharpclosed}. It carries the join there to a join
in $C(A)$, so that
\[
     \beta_Z(T_X^\sharp(F))
        =\cl_{\Sigma A}\!\left(\bigcup_{x\in\beta_U(F)}\rho_X(x)\right).
\]
Even if each lower section is Scott closed, the union need not be.

\newpage
\subsection{The gluing criterion}\label{sec:theoremC}

We can now read the two tests side by side. For the same closed parts
$F$ of $U$ and $B$ of $Z$ we have
\[
 \begin{array}{rcl}
  \text{closed in }X &\Longleftrightarrow& T_X(F)\subseteq B,\\
  \text{Scott closed in }P_X &\Longleftrightarrow& T_X^\sharp(F)\subseteq B.
 \end{array}
\]
Every $x\in\beta_U(F)$ satisfies $c_x\subseteq F$, so
$T_X^\sharp(F)\subseteq T_X(F)$. Thus each open $v$ of $X$ gives a Scott
open of $P_X$ by evaluation. Write $\tau_X$ for the topology of these
opens:
\begin{equation}\label{eq:comparison}
 r_X:\SL P_X\longrightarrow X,\qquad
 r_X^*(v)=\{p\in P_X:p^*(v)=1\},\qquad
 \tau_X=r_X^*[\Om X]\subseteq\sigma(P_X).
\end{equation}
This is a locale map since evaluation preserves arbitrary joins and
finite meets. Moreover $r_X^*$ is injective: its values determine the
restrictions to both pieces by reconstruction there, and the restrictions
determine $v$ by Lemma~\ref{lem:pairs}. Thus even before we know whether
$X$ is reconstructible, we have a space $(P_X,\tau_X)$ presenting it.

\begin{main}[Admissible Artin gluing]\label{thm:C}
Let $U$ be an open sublocale of $X$ and $Z$ its closed complement.
Suppose both are reconstructible. The following are equivalent:
\begin{enumerate}[label=\textup{(\roman*)}]
\item $X$ is reconstructible;
\item $\tau_X=\sigma(P_X)$;
\item $T_X=T_X^\sharp$, that is, for every $F\in\Cl(U)$,
\begin{equation}\label{eq:criterion}
        Z\cap\ell F=
        \bigvee_{\substack{x\in\Sel(U)\\x\in F}}^{\Cl(Z)}
                      (Z\cap c_{jx}).
\end{equation}
\end{enumerate}
We call the gluing, or its trace, \emph{admissible} in this case.
\end{main}
\begin{proof}
Suppose first that $X$ is reconstructible. Its selected points distinguish
opens. Only now may we apply Proposition~\ref{prop:fibres} to identify
$P_X$ with $\Sel(X)$, with precisely the order used above. Under this
identification~\eqref{eq:comparison} is the counit~\eqref{eq:counit}.
It is an isomorphism by hypothesis, giving \textup{(ii)}.

If \textup{(ii)} holds, take any $F$ and put $B=T_X^\sharp(F)$. The
second test above holds, so the first must also hold: the Scott-closed
set comes from $X$, and its two restrictions recover the very same
$F,B$ since $\beta_U,\beta_Z$ are injective. This gives
$T_X(F)\subseteq T_X^\sharp(F)$ and proves \textup{(iii)}.

Conversely, \textup{(iii)} makes the two tests identical. Thus $r_X^*$
is also surjective. By Lemma~\ref{lem:orderpairs} and
Theorem~\ref{thm:equivalence}, $\SL P_X$ is reconstructible. A locale
isomorphism preserves and reflects selection, so $X$ is reconstructible.
\end{proof}

If equality fails at $F$, the proof gives a particular missing open:
take the complement in $P_X$ of the set represented by
$(F,T_X^\sharp(F))$. No search through the Scott opens is needed.

Notice that the two topologies already agree on each piece, by
reconstruction of the pieces and Lemma~\ref{lem:orderpairs}. They also
give the same specialization order: $p\le q$ in $\Pt(X)$ means exactly
that every open of $X$ containing $p$ contains $q$, and the specialization
order of $\Sigma P_X$ is the given order. Thus neither the two subspace
topologies nor even all the comparisons between the pieces will detect
the missing open.

\newpage
\subsection{Prescribing the order between the pieces}\label{sec:prescribesections}

Let us now start without $X$. For each $x\in D$, choose which points
of $A$ are to lie below it. The choice $\rho(x)$ must be lower, and
$x\le y$ must imply $\rho(x)\subseteq\rho(y)$, by transitivity.
If directed suprema in $A$ are to remain suprema after gluing, each
$\rho(x)$ must also be Scott closed. Do we need the assignment $\rho$
itself to be Scott continuous?

\begin{proposition}[Classification by closed sections]\label{prop:sections}
For fixed reconstructible pieces $U,Z$, the admissible traces, ordered
pointwise by inclusion, are order isomorphic to the monotone maps
$\rho:D\to C(A)$ with their pointwise order. The mutually inverse
assignments are
\begin{equation}\label{eq:classify}
 \rho_T(x)=\beta_Z(T(c_x)),\qquad
 T_\rho(F)=\bigvee_{x\in\beta_U(F)}^{\Cl(Z)}\beta_Z^{-1}(\rho(x)).
\end{equation}
\end{proposition}
\begin{proof}
The first assignment is monotone in $x$ since $x\le y$ gives
$c_x\subseteq c_y$. For the second, $\beta_U$ takes finite closed unions
to unions and bottom to the empty set. Thus $T_\rho$ preserves finite
joins, including bottom, and gives a gluing by Section~\ref{sec:closedpairs}.
Since $\beta_U(c_y)=\down_D y$, we have
\[
             \beta_Z(T_\rho(c_y))
                 =\bigvee_{x\le y}^{C(A)}\rho(x)=\rho(y).
\]
Here the last join has a greatest term. This proves $\rho_{T_\rho}=\rho$.
For any trace $T$ the other composite is $T_{\rho_T}=T^\sharp$ by
\eqref{eq:sharpclosed}. Consequently $(T_\rho)^\sharp=T_\rho$, so
Theorem~\ref{thm:C} gives admissibility, and $T_{\rho_T}=T$ for every
admissible $T$. Both assignments preserve the indicated orders.
\end{proof}

Thus monotonicity suffices. For instance, take $D$ to be the antichain
of positive integers and $A$ the chain $\mathbb N_{>0}\cup\{\infty\}$.
Both are pre-sober since their nonempty irreducible Scott-closed sets
are principal. Prescribe $\rho(n)=\down_A n$. No $n$ has $\infty$ below
it. Yet the least closed part of $A$ needed when we take \emph{all} of
$D$ contains $\infty$: the union of the sections contains the increasing
chain of finite elements. This explains the closed join in~\eqref{eq:criterion}.

We can say precisely what continuity would add:
\[
        T_\rho\text{ preserves all joins}
                 \quad\Longleftrightarrow\quad
        \rho:D\to C(A)\text{ is Scott continuous}.
\]
Indeed, $x\mapsto c_x$ preserves directed suprema by
Proposition~\ref{prop:seltrace}, giving the forward implication.
Conversely, for $B\in\Cl(Z)$ the set
$E=\{x:\rho(x)\subseteq\beta_Z(B)\}$ is Scott closed by continuity.
By~\eqref{eq:classify}, $T_\rho(F)\subseteq B$ if and only if
$F\subseteq\beta_U^{-1}(E)$. This gives a right adjoint to $T_\rho$.

\begin{corollary}[Correction on fixed pieces]\label{cor:fixedcorrection}
$T^\sharp$ is the greatest admissible trace below $T$ and the unique
admissible trace giving the same order between the pieces. Its gluing
is $\SL P_X$ for $X=X_T$, with the open part $D$.
\end{corollary}
\begin{proof}
We have $\rho_{T^\sharp}=\rho_T$ and $T^\sharp\subseteq T$ pointwise.
If $S$ is admissible and $S\le T$, then $S=S^\sharp\le T^\sharp$.
Uniqueness follows from the proposition. Lemma~\ref{lem:orderpairs}
identifies the closed pairs for $T^\sharp$ with $C(P_X)$, respecting
the two restrictions and carrying $(\bot,Z)$ to $A$.
\end{proof}

\newpage
\subsection{Which meets of opens have to be preserved?}\label{sec:attachments}

To compare with the usual formulation of Artin gluing, let $V$ be open
in $U$. The largest open of $X$ whose restriction lies below $V$ is
$j_*V$, where $j^*\dashv j_*$. Its closed complement is $\ell(V^c)$,
by~\eqref{eq:closedimage}. Hence the \emph{attachment} on opens is
\begin{equation}\label{eq:attachment}
        \gamma:\Om U\longrightarrow\Om Z,\qquad
        \gamma(V)=i^*j_*V=(T_X(V^c))^c.
\end{equation}
Complementation of~\eqref{eq:pairs} gives the familiar presentation
\cite[Definition~2.6 and Theorem~2.9]{FM}
\[
       \Om X\cong\{(W,V)\in\Om Z\times\Om U: W\le\gamma(V)\}.
\]
Here the closed piece is listed first. Any map preserving finite meets,
including top, defines such a gluing by taking complements as
in~\eqref{eq:attachment}. It need not be the inverse image of a locale map.

Recall that $p_x$ is the largest open missed by $x$. Since selected
points distinguish opens of $U$, taking complements of
$V^c=\bigvee_{x\in\beta_U(V^c)}c_x$ gives the first formula below.
Taking complements in~\eqref{eq:sharpclosed} gives the second:
\begin{equation}\label{eq:sharpopen}
       V=\bigwedge_{\substack{x\in D\\V\le p_x}}^{\Om U}p_x,
       \qquad
       \gamma^\sharp(V)=
            \bigwedge_{\substack{x\in D\\V\le p_x}}^{\Om Z}\gamma(p_x).
\end{equation}
Here $\gamma^\sharp(V)=(T_X^\sharp(V^c))^c$; the meet of an empty
family is the top open in the indicated locale.
Thus Theorem~\ref{thm:C} asks exactly that $\gamma$ preserve the
presentations on the left, i.e., $\gamma=\gamma^\sharp$. The order
reverses: $\gamma^\sharp$ is the \emph{least} admissible attachment above
$\gamma$. Preservation of all meets suffices. So does finite-meet
preservation if each open is a finite meet of selected $p_x$'s: the
meet on the right is then at most the meet over that finite presentation,
which is $\gamma(V)$, and the reverse inequality always holds.

\begin{example}[The cofinite attachment]\label{ex:sequenceglue}
For the convergent sequence, $\gamma(V)=1$ precisely when $V$ contains
all but finitely many terms: this is exactly when adjoining the limit
to $V$ gives an open set. Every $p_n=\mathbb N\setminus\{n\}$ has
value $1$. Thus $\gamma^\sharp$ is constantly $1$, whereas
$\gamma(\varnothing)=0$. Equivalently $T_X^\sharp$ is constantly empty,
but $T_X(\mathbb N)=\{a\}$. The missing open of
Section~\ref{sec:theoremC} is $\{a\}$. Correction gives the discrete
space on the terms and the limit. In particular $r_X$ need not preserve
selection: it takes evaluation at $a$ to the unselected limit of the
sequence (Example~\ref{ex:counit}).
\end{example}

\begin{example}[An admissible attachment need not preserve all meets]\label{ex:chainattach}
Return to the chain $D=\mathbb N\cup\{\infty\}$ with one extra point
$z$ below $\infty$ alone, as in Section~\ref{sec:localbeneath}. Take
$U=\SL D$ and $Z=\one$. Prescribe the empty section at every finite
$n$ and $\{z\}$ at $\infty$. This monotone assignment gives an admissible
gluing by Proposition~\ref{prop:sections}, although it does not preserve
the directed supremum of the finite elements. Here $\gamma(V)=1$ exactly
when $\infty\in V$. Each tail $\up_D n$ has value $1$, but their meet
has value $0$: their intersection $\{\infty\}$ has empty Scott interior.

In both examples the finite initial segments have empty trace and their
closed join reaches the closed piece. Only in the second does forming
that join \emph{inside the open piece} supply a selected point witnessing
the new trace.
\end{example}

\newpage
\subsection{How far does preservation of selection take us?}\label{sec:tracefamilies}

In the convergent sequence we lose the limit when we select points of
the whole locale. Suppose we lose no selected point of either piece.
By Corollary~\ref{cor:separatepieces} we can then distinguish all opens
of $X$. Do we also obtain every Scott open of the recovered order?

There is a way to ask this question entirely in terms of joins. We know
which joins the trace must preserve for reconstruction. Let us first find
those it must preserve to retain the selected points of $Z$.

\begin{proposition}\label{prop:tracefamilies}
The closed inclusion $i:Z\hookrightarrow X$ preserves selection if and
only if, for every Scott-closed family $\mathcal H$ in $\Cl(U)$,
\begin{equation}\label{eq:tracefamilies}
       T_X\!\left(\bigvee\mathcal H\right)
          =\bigvee_{F\in\mathcal H}^{\Cl(Z)} T_X(F).
\end{equation}
\end{proposition}
\begin{proof}
Write $T=T_X$. Suppose $i$ preserves selection and put
$B_0=\bigvee_{F\in\mathcal H}T(F)$. In the description~\eqref{eq:pairs}
consider the family
\[
      \mathcal E=\{(F,B)\in\Cl(X): F\in\mathcal H,\ B\subseteq B_0\}.
\]
It is lower. For a directed subfamily, the join $F$ of its first
coordinates belongs to $\mathcal H$. Thus $T(F)\subseteq B_0$, and
\eqref{eq:pairjoin} puts the join of the pairs in $\mathcal E$.
Hence $\mathcal E$ is Scott closed. Since it contains $(F,T(F))$ for
every $F\in\mathcal H$, its join has second coordinate containing
$T(\bigvee\mathcal H)$.

Let $z$ be any selected point of $Z$ in this last trace. Then
$(\bot,c_z)$ is the closure of $iz$, so is $C$-compact in $\Cl(X)$.
It lies below $\bigvee\mathcal E$ and therefore belongs to $\mathcal E$.
We obtain $c_z\subseteq B_0$. Selected points distinguish opens in $Z$,
so $T(\bigvee\mathcal H)\subseteq B_0$. Monotonicity gives equality.

Conversely, let $\mathcal E$ be any Scott-closed family of closed pairs.
Its first projection $\mathcal H=r[\mathcal E]=\ell^{-1}[\mathcal E]$
is Scott closed, as in Theorem~\ref{thm:B}. By~\eqref{eq:tracefamilies}
and~\eqref{eq:pairjoin} the second coordinate of $\bigvee\mathcal E$ is
just the join of the second coordinates: each $T(F)$ is already contained
in the corresponding $B$. These coordinates form a Scott-closed family
in $\Cl(Z)$, being exactly the $B$ with $(\bot,B)\in\mathcal E$ by
lowerness. Thus if $z$ is selected in $Z$ and $(\bot,c_z)$ lies below
$\bigvee\mathcal E$, then $c_z$ belongs to this family. This proves
selection of $iz$.
\end{proof}

\begin{corollary}\label{cor:boundsattach}
If every pair in $D$ has a finitely generated set of common upper bounds,
then the gluing is admissible if and only if $i$ preserves selection.
\end{corollary}
\begin{proof}
Necessity follows from Proposition~\ref{prop:fibres}. For the converse,
given $F\in\Cl(U)$ use the family of all $G\subseteq c_x$ in $\Cl(U)$
for some $x\in\beta_U(F)$. Under $\beta_U$ this is precisely
$\mathcal B_{\beta_U(F)}$ from Proposition~\ref{prop:localbounds}, hence
Scott closed by its proof. Its join is $F$ and the join of its traces is
$T_X^\sharp(F)$. Apply~\eqref{eq:tracefamilies} and Theorem~\ref{thm:C}.
\end{proof}

The distinction is now quite precise. For reconstruction we must
preserve the join of $\{c_x:x\in\beta_U(F)\}$ for every $F$. This family
need not be Scott closed. The corollary works because we can enlarge it
to a Scott-closed family without changing either its join or the join of
its traces. Can we always do this?

\newpage
\subsection{All the points and too few opens}\label{sec:rows}

The answer is no. In the following example a Scott-closed family
containing all the principal ideals must also contain a set whose
trace is strictly larger than the join of their traces.

\begin{example}\label{ex:rows}
Arrange the elements of $D=\mathbb N_{>0}\times\mathbb N_{>0}$ in rows
$L_n=\{n\}\times\mathbb N_{>0}$. Put
\[
           (m,j)<(n,k)\quad\Longleftrightarrow\quad m>n
                                        \ \text{and}\ j\le k .
\]
Thus a point in column $k$ lies above the first $k$ points of every
row with larger row number, but above no other point of its own row.
Every directed set has a greatest element: choose a member with least
row number. A common upper bound in the set of this member and any
other must be the chosen member itself. Thus the Scott opens are all
upper sets. Every irreducible closed set is directed, by using the
principal upper sets of two of its members, and hence principal.

Take $U=\SL D$ and $Z=\one$ with point $a$. Both are reconstructible.
A closed part $F$ of $U$ is just a lower set. Prescribe
\[
      T(F)=
      \begin{cases}
          Z,& F\cap L_n\text{ is infinite for some }n,\\
          \bot,&\text{otherwise}.
      \end{cases}
\]
This preserves finite unions and the empty set. Each principal ideal
meets every row in a finite set. Thus $T^\sharp$ is constantly $\bot$,
although $T(D)=Z$. In particular $a$ is incomparable with every point
of $D$ in $P_X$. Its singleton is Scott open there but is missing from
$X=X_T$: the complementary pair $(D,\bot)$ fails~\eqref{eq:pairs}.

Why is $a$ nevertheless selected in $X$? Let $\mathcal H$ be a
Scott-closed family of lower sets in $D$. Its join is its union. If
the union meets $L_n$ infinitely, then for every $k$ some member
contains a point $(n,t)$ with $t\ge k$. That member contains
\[
       H_k=\down_D\{(n+1,1),\ldots,(n+1,k)\}.
\]
By lowerness $H_k\in\mathcal H$. These sets increase with $k$, so
$\bigcup_k H_k\in\mathcal H$. This member contains the whole next
row. Thus if $T(\bigvee\mathcal H)=Z$, some member of $\mathcal H$
already has trace $Z$. This proves~\eqref{eq:tracefamilies}, and
Proposition~\ref{prop:tracefamilies} gives the assertion.

Every ordinary point factors through one of the two fibres, according
as it belongs to the designated open or misses it. Both fibres are
Scott locales of sober spaces, so all their points are selected. Thus
all points survive, yet the gluing is not admissible.

In fact $X$ is not the Scott locale of \emph{any} poset $Q$. Otherwise
evaluation would embed $Q$ in $\Pt(X)=D\sqcup\{a\}$. Every directed
subset of this order has a greatest element, so the same would hold in
$Q$. As for $D$, all upper sets of $Q$ would be Scott open and its
Scott space sober. Evaluations would therefore exhaust $\Pt(X)$, making
every upper set of $\Pt(X)$ open, contrary to the singleton $\{a\}$.
\end{example}

The contrast with Example~\ref{ex:sequenceglue} is instructive. There
the comparison $r_X:\SL P_X\to X$ sends a selected point to an unselected
one. Here it preserves selection and still fails to be an isomorphism.
In both cases it induces isomorphisms on the two fibres. This suggests
that, when we compare two gluings, we should first ask what their maps
do on each fibre.

\clearpage
\section{Maps and correction}\label{sec:maps}

Give the set $\{0,1\}$ first the discrete topology and then the
Sierpi\'nski topology, with $\{1\}$ open. Designate $\{1\}$ in both
spaces. The identity maps on the two singletons fit together to give
a continuous map from the first space to the second. In the reverse
direction the very same two maps no longer fit together: the inverse
image of the open singleton $\{0\}$ would have to be open.

What has changed? In the first space the closure of $1$ misses $0$.
In the second it contains $0$. A continuous map may introduce such a
comparison between images, but cannot destroy one already present.
Let us first express the corresponding condition for closed parts.

\subsection{Which pairs of maps fit together?}\label{sec:maptest}

A \emph{mark} on a locale $X$ is an open $u_X$, or equivalently its
classifying map $\chi_X:X\to\Si$. Write $U_X,Z_X$ for its open and
closed fibres. A map $f:X\to Y$ is \emph{over $\Si$} if
$\chi_Y f=\chi_X$, that is, $f^*(u_Y)=u_X$. It then induces a map on
each fibre by the pullback property in $\Loc$.

We are given the outside arrows of the following diagram. Is there
a middle arrow over $\Si$ making both squares commute?
\[
\begin{array}{ccccc}
 U_X&\xrightarrow{\quad j_X\quad}&X&\xleftarrow{\quad i_X\quad}&Z_X\\[1pt]
 \big\downarrow\rlap{$\scriptstyle\,g$}&&
 \big\downarrow\rlap{$\scriptstyle\,f\;?$}&&
 \big\downarrow\rlap{$\scriptstyle\,h$}\\[1pt]
 U_Y&\xrightarrow{\quad j_Y\quad}&Y&\xleftarrow{\quad i_Y\quad}&Z_Y
\end{array}
\]
Start with $F$ closed in $U_Y$. Extending its inverse image to $X$
forces us to include $T_X(g^{-1}F)$ in $Z_X$. Extending $F$ first in
$Y$ and then pulling back gives $h^{-1}T_Y(F)$ on that same fibre.
Does this contain everything the first construction requires?

For the moment all locale maps are allowed. The following is the
ordinary Artin gluing calculation for maps; see Niefield
\cite[\S4 and Corollary~7.4]{Niefield}. We give it in terms of traces
so that we can see which part of the argument changes under correction.

\begin{lemma}\label{lem:maptest}
Let $g:U_X\to U_Y$ and $h:Z_X\to Z_Y$ be locale maps. They are induced
by a map $f:X\to Y$ over $\Si$ if and only if
\begin{equation}\label{eq:tracecompat}
        T_X(g^{-1}F)\subseteq h^{-1}T_Y(F)
                    \qquad(F\in\Cl(U_Y)).
\end{equation}
Such a map is unique. On closed pairs its inverse image is
\begin{equation}\label{eq:mappairs}
              f^{-1}(F,B)=(g^{-1}F,h^{-1}B).
\end{equation}
\end{lemma}
\begin{proof}
Restriction to either fibre commutes with inverse image, forcing
\eqref{eq:mappairs}. Apply it to the least pair $(F,T_Y(F))$ over
$F$. The result must be a closed pair in $X$, giving~\eqref{eq:tracecompat}
by Lemma~\ref{lem:pairs}.

Conversely, if $T_Y(F)\subseteq B$, then~\eqref{eq:tracecompat} gives
$T_X(g^{-1}F)\subseteq h^{-1}B$. Thus~\eqref{eq:mappairs} is well defined.
It preserves arbitrary intersections and finite closed unions, including
the nullary operations, since these are componentwise. By complementation
it defines a locale map. The pair $(\bot,Z_Y)$ pulls back to $(\bot,Z_X)$,
so the map is over $\Si$. Every $F$ occurs in $(F,T_Y(F))$ and every $B$
in $(\bot,B)$. Consequently the induced fibre maps are exactly $g,h$.
\end{proof}

In the opening example, take $F$ to be the whole open fibre. Then
\eqref{eq:tracecompat} reads $\varnothing\subsetneq\{0\}$. Requiring
equality would discard the continuous map with which we began.

\newpage
\subsection{When can we test just the points?}\label{sec:maporder}

Henceforth the two fibres of each marked locale are reconstructible.
Write $D_X=\Sel(U_X)$ and $A_X=\Sel(Z_X)$, and similarly for $Y$.
Recall the order $P_X$ of Section~\ref{sec:orderpairs} and its sections
$\rho_X(x)=\{z\in A_X:iz\le jx\}$. In particular the points used to
form $P_X$ are selected \emph{in their respective fibres}.

Suppose that $g,h$ preserve selection. They induce Scott-continuous
maps $d=\Sel(g):D_X\to D_Y$ and $a=\Sel(h):A_X\to A_Y$ by
Theorem~\ref{thm:adjunction}. Together these give a set map
$t:P_X\to P_Y$. The only comparisons it could fail to preserve are
those from the closed piece to the open piece.

\begin{main}[Gluing maps]\label{thm:D}
With these hypotheses the following are equivalent:
\begin{enumerate}[label=\textup{(\roman*)}]
\item $a[\rho_X(x)]\subseteq\rho_Y(d(x))$ for every $x\in D_X$;
\item $t$ is monotone;
\item $t$ is Scott continuous;
\item the pair $g,h$ is compatible after correction, i.e.,
\begin{equation}\label{eq:corrcompat}
      T_X^\sharp(g^{-1}F)\subseteq h^{-1}T_Y^\sharp(F)
                                  \qquad(F\in\Cl(U_Y)).
\end{equation}
\end{enumerate}
Compatibility~\eqref{eq:tracecompat} implies these conditions. If $X$
is reconstructible, they also imply~\eqref{eq:tracecompat}. If both
$X$ and $Y$ are reconstructible, this gives precisely the maps
$X\to Y$ over $\Si$ in $\LC$, each from a unique pair of fibre maps.
\end{main}
\begin{proof}
The opening observation gives \textup{(i)}$\iff$\textup{(ii)}.
For a directed set contained in $A_X$, its supremum and that of its
image are computed in the closed pieces, so $a$ preserves it. A directed
set meeting $D_X$ has a cofinal directed part in $D_X$. Under
\textup{(ii)} the image of this part is cofinal in the image of the set, so
we may use $d$ instead. This proves \textup{(iii)} by
Lemma~\ref{lem:orderpairs}. The converse is immediate.

By Corollary~\ref{cor:fixedcorrection} the corrected locales are
$\SL P_X,\SL P_Y$, with fibres identified with the original ones by
reconstruction. Under \textup{(iii)}, $\SL t$ is over $\Si$ since
$t^{-1}(D_Y)=D_X$. Its fibre maps are $g,h$ by the equivalence of
Theorem~\ref{thm:equivalence}. Thus Lemma~\ref{lem:maptest} gives
\textup{(iv)}. Conversely the map supplied by \textup{(iv)} acts on the
evaluation points as $t$, and locale maps preserve specialization order.
This gives \textup{(ii)}.

An original map likewise preserves the comparisons in $P_X$, giving
\textup{(ii)}. If $X$ is reconstructible, $T_X=T_X^\sharp$ while
$T_Y^\sharp\le T_Y$, so \textup{(iv)} gives~\eqref{eq:tracecompat}.
Finally, for reconstructible totals, Proposition~\ref{prop:fibres}
identifies their selected points with the disjoint unions of the
selected points of the fibres. Hence a map over $\Si$ preserves
selection exactly when both fibre maps do.
\end{proof}

Why is it the \emph{source} that occurs in the converse? Take $X$ to be
the convergent sequence of Example~\ref{ex:sequenceglue}, and $Y$ the
discrete space on the same set, with the same mark. The identity maps on
the fibres preserve selection. Both orders are antichains, so every
comparison is respected. Yet these maps do not fit together from $X$
to $Y$: at the whole open fibre,~\eqref{eq:tracecompat} would require
$\{a\}\subseteq\varnothing$. The target is already reconstructible.

\newpage
\subsection{The universal property of correction}\label{sec:coreflection}

In Corollary~\ref{cor:fixedcorrection} we kept the two pieces fixed.
Now let both vary. If a map from a reconstructible locale into $X$
respects selection on each fibre, can we still use that map when we
supply $P_X$ with all its Scott opens?

\begin{definition}\label{def:marked}
Let $\MC$ have as objects the marked locales $X\to\Si$ with both
fibres reconstructible. An arrow is a locale map over $\Si$ whose two
fibre maps preserve selection.
\end{definition}

Identities and composites have this property. We do not require the
map on the whole locale to preserve selection: that would exclude
$r_X$ for the convergent sequence. The slice $\LC/\Si$ consists of
reconstructible locales with a designated open and maps in $\LC$
pulling back that open exactly. Its inclusion $J:\LC/\Si\to\MC$ is
well defined by Proposition~\ref{prop:fibres} and fully faithful by
Theorem~\ref{thm:D}.

\begin{main}[Correction as a coreflection]\label{thm:E}
The inclusion $J$ has a right adjoint $R$. For $X\in\MC$,
\[
       RX=\SL P_X\quad\text{with designated open }D_X.
\]
The counit is the comparison $r_X:JRX\to X$ of~\eqref{eq:comparison}.
Thus for $W\in\LC/\Si$ there is a natural bijection
\begin{equation}\label{eq:coreflection}
     (\LC/\Si)(W,RX)\ \longrightarrow\ \MC(JW,X),
                     \qquad k\longmapsto r_X\circ Jk .
\end{equation}
\end{main}
\begin{proof}
The locale $RX$ is reconstructible by Lemma~\ref{lem:orderpairs}
and Theorem~\ref{thm:equivalence}. Evaluation pulls $u_X$ back to
$D_X$. On the two fibres $r_X$ is just
\[
  \varepsilon_{U_X}:\SL D_X\longrightarrow U_X,\qquad
  \varepsilon_{Z_X}:\SL A_X\longrightarrow Z_X,
\]
as is seen by evaluating the restrictions of each open of $X$.
These are isomorphisms. Use them to identify corresponding fibres.

For $f:X\to Y$ in $\MC$, Theorem~\ref{thm:D} supplies the unique map
$Rf:RX\to RY$ with the same fibre maps. Equivalently $Rf=\SL t$ for
$t(p)=fp$ on $P_X$. This respects identities and composition.
The two paths in
\[
\begin{array}{ccc}
 JRX &\xrightarrow{\quad J(Rf)\quad}& JRY\\[1pt]
 \big\downarrow\rlap{$\scriptstyle\,r_X$}&&
 \big\downarrow\rlap{$\scriptstyle\,r_Y$}\\[1pt]
 X &\xrightarrow{\quad f\quad}& Y
\end{array}
\]
agree on both fibres, hence are equal by Lemma~\ref{lem:maptest}.

Now let $f:JW\to X$ be given. Its fibre maps satisfy~\eqref{eq:tracecompat}.
By Theorem~\ref{thm:D} they also satisfy~\eqref{eq:corrcompat}. Since
$T_W^\sharp=T_W$, this is precisely compatibility for a map $W\to RX$.
The resulting map $k$ lies in $\LC/\Si$ and has $r_X\circ Jk=f$.
Any factor must induce these same fibre maps, proving uniqueness.
Under the fibre identifications the bijection keeps the two maps
unchanged. Composition on either side is componentwise, proving
naturality in both variables.
\end{proof}

Consider a consequence for the convergent sequence $X$, marked by
its terms. If $W$ is reconstructible and $f:W\to X$ is over $\Si$,
the fibre maps automatically preserve selection: their targets are
discrete locales. Hence $f$ factors through the discrete locale on the
terms and the limit. In particular the closed fibre of $W$ must also
be open: it is the inverse image under the factor of the now open
singleton $\{a\}$. This conclusion about the source is not apparent
from the opens of the original target.

\newpage
\subsection{Why the adjunction reverses on opens}\label{sec:mapopens}

Let us translate the conclusion back to the attachment
$\gamma_X:\Om U_X\to\Om Z_X$ of~\eqref{eq:attachment}. For the fibre
maps $g,h$ of $f:X\to Y$, put $u=g^*$ and $v=h^*$. Applying
\eqref{eq:tracecompat} to $F=V^c$ and taking complements gives
\begin{equation}\label{eq:mapopens}
       v\gamma_Y\le\gamma_Xu,\qquad
       f^*(W,V)=(vW,uV).
\end{equation}
The pair now lists the closed fibre first. The inequality says that
the image of $(\gamma_Y(V),V)$, the \emph{largest} open pair over $V$,
is allowed. It need not be the largest pair over $uV$. This is the
distinction between preserving the designated open and also preserving
the chosen largest extensions; compare \cite[Definitions~3.8--3.9]{FM}.

The order right adjoint has a similar description. For an open pair
$(B,H)$ of $X$ one has
\[
       f_*(B,H)=\bigl(v_*B\wedge\gamma_Y(u_*H),\ u_*H\bigr).
\]
Indeed $f^*(W,V)\le(B,H)$ says $W\le v_*B$ and $V\le u_*H$.
For the largest possible $V$ we must still impose $W\le\gamma_Y(V)$,
giving the indicated meet.

Write $\Att^{\mathrm{all}}$ for the category of attachments between
the opens of reconstructible locales. Objects include the two pieces;
the attachments preserve finite meets, including top. An arrow
$\gamma_Y\to\gamma_X$ is a pair $(u,v)$ of inverse images of maps in
$\LC$ satisfying~\eqref{eq:mapopens}. Composition is componentwise:
if $v'\gamma_W\le\gamma_Yu'$, then
$vv'\gamma_W\le v\gamma_Yu'\le\gamma_Xuu'$. Write $\Att$ for the full
subcategory of admissible attachments.

\begin{corollary}\label{cor:slice}
There are equivalences
\[
  (\Att^{\mathrm{all}})^{\op}\simeq\MC,\qquad
         \Att^{\op}\simeq\LC/\Si\simeq\DC/\two .
\]
In the attachment direction, $Q(\gamma)=\gamma^\sharp$ and
$Q(u,v)=(u,v)$ define a left adjoint to the inclusion
$I:\Att\hookrightarrow\Att^{\mathrm{all}}$.
\end{corollary}
\begin{proof}
The pair construction of Section~\ref{sec:closedpairs} and
\eqref{eq:attachment} recover the objects in either direction up to the
canonical identifications of the pieces. Lemma~\ref{lem:maptest} and
\eqref{eq:mapopens} give precisely the arrows. Theorems~\ref{thm:C}
and~\ref{thm:D} give the restriction. Since $\Si=\SL\two$, the last
equivalence follows from Theorem~\ref{thm:equivalence}: a map to $\two$
classifies a Scott open.

By Corollary~\ref{cor:fixedcorrection}, $R$ replaces $\gamma$ by
$\gamma^\sharp$. Theorem~\ref{thm:E} keeps both fibre maps. Reversing
the arrows gives $Q\dashv I$ with unit $\gamma\to I(\gamma^\sharp)$
given by the two identity maps, since $\gamma\le\gamma^\sharp$.
\end{proof}

To see explicitly what is gained by allowing the pieces to vary,
take any two component inverse images as above. Theorem~\ref{thm:D}
gives
\[
 v\gamma_Y\le\gamma_Xu
        \quad\Longrightarrow\quad
 v\gamma_Y^\sharp\le\gamma_X^\sharp u .
\]
If $\gamma_X$ is admissible, this says that the same $(u,v)$ gives the
unique extension from the opens of $Y$ to those of $RY$ with values in
$\Om X$. Indeed the unit includes the original open pairs among the
corrected ones. Any extension still carries the mark $(0,1)$ to the
mark, so it induces maps on the fibres. These are forced by the old
pairs, which already project onto both coordinates. Now apply
Lemma~\ref{lem:maptest}. One cannot simply move $v$ through the meet
in~\eqref{eq:sharpopen}: inverse images need not preserve infinite meets.

\newpage
\subsection{Which fibre needs to preserve selection?}\label{sec:pointprobe}

Theorem~\ref{thm:E} requires both fibre maps to preserve selection.
There are really two questions here. Will the maps still fit together
after correction? If so, will the resulting map belong to $\LC$?
For the second, both maps must preserve selection, since the corrected
locales are reconstructible (Theorem~\ref{thm:D}). For the first, the
two fibres play different roles.

Let $g:U_X\to U_Y$ and $h:Z_X\to Z_Y$ be \emph{ordinary} locale maps.
The corrected inequality~\eqref{eq:corrcompat} is equivalent to
\begin{equation}\label{eq:onetest}
       T_X(c_x)\subseteq h^{-1}T_Y^\sharp(c_{gx})
                           \qquad(x\in D_X).
\end{equation}
Indeed, use $F=c_{gx}$ in~\eqref{eq:corrcompat}; the join on the left
contains the term indexed by $x$. Conversely, for $x\in g^{-1}F$ we
have $c_{gx}\subseteq F$. Thus~\eqref{eq:onetest} bounds each term in
$T_X^\sharp(g^{-1}F)$ by $h^{-1}T_Y^\sharp(F)$. No interchange of an
inverse image and an arbitrary closed join is involved.

\begin{proposition}[A test with a one-point closed fibre]\label{prop:pointprobe}
For an ordinary locale map $g:U\to V$ between reconstructible locales,
the following are equivalent:
\begin{enumerate}[label=\textup{(\roman*)}]
\item $g$ preserves selection;
\item for all gluings with open fibres $U,V$ and reconstructible closed
fibres, every compatible pair $(g,h)$ of ordinary maps remains compatible
after correction;
\item the assertion in \textup{(ii)} holds when both closed fibres are
$\one$ and $h=\id_{\one}$.
\end{enumerate}
\end{proposition}
\begin{proof}
Assume \textup{(i)}. For each selected $x$ original compatibility gives
\[
  T_X(c_x)\subseteq T_X(g^{-1}c_{gx})
       \subseteq h^{-1}T_Y(c_{gx})=h^{-1}T_Y^\sharp(c_{gx}).
\]
The equality holds because $gx$ is selected, so contributes its own
term in~\eqref{eq:sharpclosed}. This proves \textup{(ii)}, hence
\textup{(iii)}.

Conversely, an ordinary point $p$ of a locale $L$ supplies a trace
$S_p:\Cl(L)\to\Cl(\one)$ by $S_p(F)=p^{-1}F$. It takes the top value
precisely when $c_p\subseteq F$, and preserves finite closed unions.
For selected $x$ in $U$ put $y=gx$. Use the traces $S_x,S_y$ on the
two sides. The maps fit together with equality since
$S_x g^{-1}=S_y$. By \textup{(iii)} and~\eqref{eq:onetest},
$S_y^\sharp(c_y)=\top$. In the two-element lattice $\Cl(\one)$ some
term must then be top. Thus for some selected $q$ we have
$c_y\subseteq c_q\subseteq c_y$. Point closures determine points, so
$y=q$ is selected.
\end{proof}

Take for $g:\one\to\SL I$ an unselected point $y$ of Isbell's example
(Example~\ref{ex:isbellgeometry}). In the proof above $x$ is the unique
point of $\one$, so $S_x$ is the identity and the source gluing is $\Si$.
The map $f:\Si\to Y$ given by $(g,\id_{\one})$ sends $0$ to the unique
point of the closed fibre and $1$ to the image of $y$ in $Y$. What
happens to this comparison?
We have
\[
                S_y(c_y)=\top,\qquad S_y^\sharp(c_y)=\bot,
\]
since no selected $q$ has $c_q=c_y$. Thus the two images are comparable
in $Y$ but not in $RY$, under the fibre identifications. There is no
factorization of $f$ through $r_Y$, even in $\Loc$: any factor would
automatically be over $\Si$ and induce the same two fibre maps.

\newpage
\subsection{Comparing the two counits}\label{sec:twocounits}

There are now two maps into $X$. The counit of Theorem~\ref{thm:adjunction}
selects points of $X$ itself. The counit of Theorem~\ref{thm:E} first
selects points in the two fibres. In what sense can we do the selection
in either order?

First observe that $r_X$ is both monic and epic in $\Loc$. Indeed,
$r_X^*$ is injective by~\eqref{eq:comparison}, so $r_X$ is epic.
Let $Y$ be any locale. If $b,c:Y\to RX$ satisfy $r_X b=r_X c$, mark
$Y$ by their common composite to $\Si$. On each fibre $r_X$ is an
isomorphism, so $b,c$ induce the same two maps. Lemma~\ref{lem:maptest}
applies without any hypothesis on the fibres of $Y$, giving $b=c$. In
particular, a factor through $r_X$, when it exists, is unique even
among ordinary locale maps.

The map on ordinary points is bijective, since each point belongs
to exactly one fibre. As the preceding example shows, its inverse
need not preserve order.

\begin{proposition}\label{prop:twocounits}
For every $X\in\MC$ there is a Scott-continuous inclusion
$s_X:\Sel(X)\hookrightarrow P_X$. In $\Loc$ we have
\begin{equation}\label{eq:counits}
  \varepsilon_X:\SL(\Sel(X))
     \xrightarrow{\ \SL s_X\ }\SL P_X
     \xrightarrow{\ r_X\ }X .
\end{equation}
The following are equivalent:
\begin{enumerate}[label=\textup{(\roman*)}]
\item $r_X$ preserves selection;
\item the selected points of $X$ distinguish its opens;
\item $s_X$ is onto;
\item $\SL s_X$ is an isomorphism;
\item $T_X$ preserves joins of Scott-closed families in $\Cl(U_X)$.
\end{enumerate}
\end{proposition}
\begin{proof}
Every point factors through one of the fibres, and both inclusions
reflect selection. For the open fibre this is Theorem~\ref{thm:B}.
For the closed fibre only reflection is needed: Scott-closed test
families in $\down_{\Cl(X)} Z_X$ are Scott closed in $\Cl(X)$ with
the same join. Thus $\Sel(X)\subseteq P_X$. By~\eqref{eq:directedpoints}
the closure of a directed supremum in $\Sel(X)$ is the join of the
point closures. It lies below the closure of \emph{any} ordinary upper
bound. Hence the supremum is unchanged in $P_X$. This proves Scott
continuity. Evaluating an open of $X$ gives~\eqref{eq:counits}.

Since $P_X$ is pre-sober, the selected points of $\SL P_X$ are precisely
the evaluations at members of $P_X$. The map $r_X$ sends each back to
that member. Thus \textup{(i)} and \textup{(iii)} are equivalent.
Proposition~\ref{prop:fibres} gives \textup{(ii)}$\Rightarrow$\textup{(iii)},
and an onto order embedding gives \textup{(iv)}. Finally \textup{(iv)}
makes $\varepsilon_X^*=(\SL s_X)^*r_X^*$ injective, giving \textup{(ii)}.
By Corollary~\ref{cor:separatepieces} and Proposition~\ref{prop:tracefamilies},
\textup{(ii)} and \textup{(v)} both say that the closed inclusion
preserves selection.
\end{proof}

For the sequence, $s_X$ misses the limit. The domain of $\varepsilon_X$
is the discrete locale on the terms alone, whereas the domain of $r_X$
is the discrete locale on the terms \emph{and} the limit. In
Example~\ref{ex:rows} the inclusion $s_X$ is onto, and the two counits
agree after identification, yet neither is invertible: the open $\{a\}$
is still missing from $X$.

In both examples the open piece is reconstructible.
What happens if we can cover the \emph{whole} locale by reconstructible
open pieces?

\clearpage
\section{Arbitrary open covers}\label{sec:covers}

In the convergent sequence, give each isolated term its own singleton
open. We have covered every selected point. Have we covered the locale?
No: the join of these opens still misses the limit. The distinction
will tell us exactly where we need the hypothesis of a cover.

\subsection{Restricting the two tests for reconstruction}\label{sec:localtests}

Write $X|u$ for the open sublocale determined by $u\in\Om X$. Put
$S=\Sel(X)$ and recall that $u_C=\{x\in S:x^*(u)=1\}$. An open $v$
of $X|u$ can be read as an open of $X$ below $u$. Can we do the same
with a Scott open of the selected points of $X|u$?

\begin{lemma}\label{lem:opencounit}
For every locale $X$, the inclusion identifies $\Sel(X|u)$ with $u_C$
as an ordered set. Under this identification the inverse image of
the counit of $X|u$ is the restriction
\begin{equation}\label{eq:opencounit}
     \varepsilon_{X|u}^*:\down u\longrightarrow\down u_C,
                   \qquad v\longmapsto v_C ,
\end{equation}
where the second interval is taken in $\sigma(S)$.
\end{lemma}
\begin{proof}
By the open part of Proposition~\ref{prop:fibres}, a selected point
of $X$ lifts to a selected point of $X|u$ precisely when it answers
yes to $u$. The order is inherited since every open of $X|u$ extends
to $X$. Now $u_C$ is Scott open in $S$. By Lemma~\ref{lem:piecetopologies},
the intrinsic Scott opens of $u_C$ are exactly the Scott opens of $S$
contained in $u_C$. Evaluation gives~\eqref{eq:opencounit}.
\end{proof}

Let $\bigvee_i u_i=1$ in $\Om X$. Write $X_i=X|u_i$,
$X_{ij}=X|(u_i\wedge u_j)$ and $S_i=(u_i)_C$. The $S_i$ cover $S$
and the two identifications of $\Sel(X_{ij})$ agree: both send a
point to its composite with the inclusion in $X$, giving $S_i\cap S_j$.

\begin{main}[Recognition on an open cover]\label{thm:F}
The map $\varepsilon_X^*$ is injective if and only if every
$\varepsilon_{X_i}^*$ is injective. The same holds for surjectivity.
In particular, $X$ is reconstructible if and only if every $X_i$ is.
\end{main}
\begin{proof}
Injectivity restricts by~\eqref{eq:opencounit}. Conversely, if $v_C=w_C$,
intersect with $S_i$. Local injectivity gives $v\wedge u_i=w\wedge u_i$.
Taking joins gives $v=w$, since $v=\bigvee_i(v\wedge u_i)$.

Surjectivity restricts too: if $W\subseteq S_i$ is Scott open there,
use global surjectivity to write $W=v_C$ in $S$ and replace $v$ by
$v\wedge u_i$. Conversely, given
$W\in\sigma(S)$, local surjectivity gives opens $v_i\le u_i$ such that
$(v_i)_C=W\cap S_i$. We may take the join of all such opens on each
piece, since taking traces preserves joins. Hence
\[
             \Bigl(\bigvee_i v_i\Bigr)_C
                 =\bigcup_i(W\cap S_i)=W .
\]
We did not have to show that the $v_i$ agree on overlaps. For this
half of the proof it even suffices that the $S_i$ cover $S$.
\end{proof}

When both tests hold locally we can say more. The two restrictions
$v_i\wedge u_j$ and $v_j\wedge u_i$ have the same trace
$W\cap S_i\cap S_j$. Injectivity on the overlap, inherited from
$X_i$, now gives equality of the opens themselves.

\begin{application}
Suppose $X$ is covered by open sublocales, each isomorphic to the
Scott locale of a pre-sober dcpo $P_i$. Then $X$ is the Scott locale
of a pre-sober dcpo, namely $\Sel(X)$, in which the $P_i$ occur as
Scott-open suborders.
\end{application}
\begin{proof}
Theorem~\ref{thm:equivalence} gives reconstruction on each piece,
Theorem~\ref{thm:F} gives it on $X$, and Lemma~\ref{lem:opencounit}
identifies each $P_i$ with $S_i$ via evaluation.
\end{proof}

\newpage
\subsection{How much of a locale can we reconstruct?}\label{sec:largestopen}

Suppose a locale fails one of the two tests. Can we remove the
difficulty by passing to a smaller open? There is a largest open
on which both tests succeed.

\begin{corollary}\label{cor:largestopen}
For every locale $X$ put
\[
        c(X)=\bigvee\{u\in\Om X:X|u\text{ is reconstructible}\}.
\]
Then $X|v$ is reconstructible exactly when $v\le c(X)$. Moreover,
as opens of $X$,
\begin{equation}\label{eq:restrictlargest}
                    c(X|v)=v\wedge c(X).
\end{equation}
\end{corollary}
\begin{proof}
The opens in the join cover $X|c(X)$, so Theorem~\ref{thm:F} applies
there. Reconstruction passes to every smaller open by
Lemma~\ref{lem:opencounit} and the restriction argument of the theorem.
The largest such open below $v$ is therefore $v\wedge c(X)$.
\end{proof}

Equivalently, $X|c(X)$ is the largest open over which the counit
is an isomorphism: the inverse image of $X|v$ under $\varepsilon_X$
is the Scott locale of $v_C$, and the induced map is the counit
of $X|v$ by~\eqref{eq:opencounit}.

\begin{example}[One point left out]\label{ex:twolimits}
In the convergent sequence the open of all the terms is discrete,
hence reconstructible. Adding the limit gives the whole locale, where
injectivity fails. Thus $c(X)$ is precisely the open of the terms.
In the example of the rows (Example~\ref{ex:rows}), we again have
$c(X)=u_X$, the open with complement the single point $a$. Indeed,
$U_X=\SL D$ is reconstructible and again the whole locale is not.
This time $a$ is selected. It is surjectivity that fails: no open
has trace $\{a\}$. In both cases the only open strictly above $u_X$
is $1$, since the closed complement is $\one$.
\end{example}

\begin{example}[No nonempty open suffices]\label{ex:noopen}
Let $X=\SL J$ for Johnstone's dcpo. In the notation of
Example~\ref{ex:counit}, $S\setminus B$ is Scott open and contains
the selected point represented by $J$ but no evaluation. This point
answers yes to every nonempty open $u$ of $J$. Thus
$(S\setminus B)\cap u_C$ is a nonempty Scott open of $u_C$. It
cannot be $v_C$ for any $v\le u$: every nonempty $v$ contains an
element $t$ of $J$, and then evaluation at $t$ belongs to $v_C$.
So $c(\SL J)=0$.
\end{example}

Can we always restrict a map to these largest opens? Even a map in
$\LS$ can fail us. Take $\one\to\SL J$ to be evaluation at any $t$.
Its source is reconstructible, but it cannot factor through the empty
open.

There is a natural class of maps for which restriction does work.
Recall that a \emph{local homeomorphism} $f:Y\to X$ admits a cover
of $Y$ by opens on each of which it is an isomorphism onto an open
of $X$.

\begin{corollary}\label{cor:localhomeo}
For every local homeomorphism $f:Y\to X$ we have $c(Y)=f^*c(X)$.
In the category of locales and local homeomorphisms, taking $X|c(X)$
is right adjoint to the inclusion of the reconstructible locales.
\end{corollary}
\begin{proof}
On each open of the given cover the identity follows
from~\eqref{eq:restrictlargest} on source and target, since an
isomorphism preserves and reflects reconstruction. Hence it holds on
$Y$. If $Y$ is reconstructible then $f^*c(X)=1$, so $f$ factors
uniquely through $X|c(X)$. Each of the same opens still maps
isomorphically onto an open of $X|c(X)$, so the factor is a local
homeomorphism. The inclusion of $X|c(X)$ is itself an open embedding,
giving the asserted universal property.
\end{proof}

\newpage
\subsection{Assembling maps on an open cover}\label{sec:covermaps}

If two opens have the same trace on the selected points, they need
not be equal. Regard the open of all the terms of the sequence and
the whole space as maps to $\Si$. Both maps preserve selection, and
they agree at every selected point. Yet they disagree at the limit.
So when we ask for agreement on overlaps, we must specify what is
to agree.

\begin{main}[Maps on an open cover]\label{thm:G}
Let $X,Y$ be arbitrary locales and let $j_i:X_i\to X$ be the
inclusions of an open cover.
\begin{enumerate}[label=\textup{(\roman*)}]
\item A locale map $g:X\to Y$ preserves selection if and only if every
$g j_i$ does.
\item Maps $g_i:X_i\to Y$ in $\LS$ which agree as locale maps on
each $X_{ij}$ are the restrictions of a unique map $g:X\to Y$ in $\LS$.
For $b\in\Om Y$ and $v\in\Om X$ we have
\begin{equation}\label{eq:covermaps}
       g^*(b)=\bigvee_i g_i^*(b),\qquad
       g_*(v)=\bigwedge_i(g_i)_*(v\wedge u_i).
\end{equation}
\end{enumerate}
\end{main}
\begin{proof}
Each $j_i$ preserves selection. Conversely, every selected $x$ of $X$
belongs to some $S_i$, so $x=j_i x_i$ with $x_i$ selected in $X_i$.
If all restrictions preserve selection, $gx=(g j_i)x_i$ is selected. This proves \textup{(i)}.

For \textup{(ii)} we first assemble the ordinary locale map.
Read $g_i^*(b)$ as an element of $\Om X$ below $u_i$. Agreement
means $g_i^*(b)\wedge u_j=g_j^*(b)\wedge u_i$. Thus the proposed
inverse image satisfies
\[
  \Bigl(\bigvee_i g_i^*(b)\Bigr)\wedge u_j
     =\bigvee_i\bigl(g_j^*(b)\wedge u_i\bigr)=g_j^*(b).
\]
The restrictions $v\mapsto v\wedge u_j$ jointly distinguish opens.
They preserve arbitrary joins and finite meets, including the top
in the respective intervals. We can therefore check all the inverse
image laws after restriction, where they hold for $g_j^*$. This
proves existence and uniqueness. Part \textup{(i)} supplies preservation
of selection. Finally $g^*(b)\le v$ exactly when
$g_i^*(b)\le v\wedge u_i$ for every $i$. Adjunction gives the second
formula in~\eqref{eq:covermaps}.
\end{proof}

For the image of a point $x$, a single piece containing it suffices.
Indeed, the largest open of $X_i$ missed by $x_i$ is $p_x\wedge u_i$.
Thus for any such $i$,
\[
           g_*(p_x)=p_{gx}=p_{g_i x_i}=(g_i)_*(p_x\wedge u_i).
\]
If the selected points distinguish opens on each overlap, agreement
there can be checked on those points alone: apply the test to the
inverse image of each $b\in\Om Y$.

The empty cover forces $0=1$ in $\Om X$ and the formulas still apply.

\begin{corollary}\label{cor:covercolimit}
The inclusions of the $X_i$ in $X$ exhibit $X$ as the colimit in
$\LS$ of the pieces and their pairwise overlaps. Applying $\Sel$
gives a colimit in $\Dcpo$. If the $X_i$ are reconstructible, these
are also colimits in $\LC$ and $\DC$, respectively.
\end{corollary}
\begin{proof}
The first assertion is the universal property in Theorem~\ref{thm:G}.
For the second, let Scott-continuous maps $S_i\to Q$ into a dcpo
agree on the intersections. They define a unique function $h:S\to Q$.
If $x\le y$, any $S_i$ containing $x$ also contains $y$, so
$h(x)\le h(y)$. For a directed set $E$ choose $S_i$ meeting it.
Then $E\cap S_i$ is directed and cofinal in $E$, and its supremum
in $S_i$ is $\sup E$. Thus $h(\sup E)=\sup h[E]$ by continuity on
that one piece. Finally Theorems~\ref{thm:F} and~\ref{thm:equivalence}
put all the objects, including the overlaps, in the indicated full
subcategories when the pieces are reconstructible.
\end{proof}

\newpage
\subsection{Where does the correction change the gluing?}\label{sec:covercorrection}

There is a second order to consider when $X$ has a designated open.
Recall from Section~\ref{sec:twocounits} that $P_X$ uses selection
\emph{in the fibres}. In particular we must keep the limit of the
sequence when restricting the correction to a neighbourhood of it.

\begin{proposition}[Correction on an open sublocale]\label{prop:covercorrection}
Let $X\in\MC$ and give $V=X|v$ the induced mark. Then $V\in\MC$
and, over $V$, we have a canonical identification
\[
             R(V)\ \cong\ (RX)|r_X^*(v)
\]
under which $r_V$ is the restriction of $r_X$.
\end{proposition}
\begin{proof}
The two fibres of $V$ are open in the corresponding fibres of $X$,
hence reconstructible. Apply Lemma~\ref{lem:opencounit} in each
fibre. Together the two identifications give
\[
         P_V=\{p\in P_X:p^*(v)=1\}=r_X^*(v).
\]
The order, including comparisons across fibres, is inherited because
every open of $V$ extends to $X$. By~\eqref{eq:comparison} this subset
is Scott open in $P_X$. Lemma~\ref{lem:piecetopologies} identifies its
Scott locale with the stated open of $\SL P_X=RX$. The marks agree
by restriction, and on an open $w\le v$ both inverse images give the
points of $P_V$ answering yes to $w$.
\end{proof}

For a cover $(v_i)$ of $X$, the $r_X^*(v_i)$ cover $RX$, with
intersections $r_X^*(v_i\wedge v_j)$. By Corollary~\ref{cor:covercolimit}
the corrected pieces therefore assemble to $RX$ in $\LC$, and also
over $\Si$ since the marks agree. Their comparisons assemble to $r_X$
as \emph{ordinary} locale maps, by the proof of Theorem~\ref{thm:G}.
They need not preserve selection on the total locales.

We can now compute $c(X)$ directly from the attachment. Write an
open of $X$ as a pair $(B,H)$, closed fibre first, as in
Section~\ref{sec:attachments}. How much of $Z_X$ may we keep if we
wish to retain the whole of $U_X$?

\begin{corollary}\label{cor:largestmarked}
The largest reconstructible open of $X\in\MC$ is $(B_0,1)$, where
$B_0$ is the largest open of $Z_X$ satisfying
\begin{equation}\label{eq:largestmarked}
     B_0\wedge\gamma_X^\sharp(O)\le\gamma_X(O)
                          \qquad(O\in\Om U_X).
\end{equation}
\end{corollary}
\begin{proof}
The condition is stable under arbitrary joins, so $B_0$ exists.
In open pairs $r_X^*$ is the inclusion: correction replaces
$\gamma_X$ by $\gamma_X^\sharp$ and keeps both coordinates.
By Theorem~\ref{thm:C} and Proposition~\ref{prop:covercorrection},
$X|(B,H)$ is reconstructible exactly when every corrected open below
$(B,H)$ is already an open of $X$.

In particular, intersect $(B,H)$ with the corrected open
$(\gamma_X^\sharp(O),O)$. For the result to be open in $X$ we need
\[
     B\wedge\gamma_X^\sharp(O)\le\gamma_X(H\wedge O)\le\gamma_X(O).
\]
Thus $B\le B_0$. Conversely, if $B\le B_0$ and $(W,O)\le(B,H)$ is
a corrected open, then $W\le B_0\wedge\gamma_X^\sharp(O)\le\gamma_X(O)$,
as required. Finally $(B_0,1)$ is open in $X$ since $\gamma_X(1)=1$.
\end{proof}

In both cases of Example~\ref{ex:twolimits}, taking $O=0$ gives
$\gamma_X^\sharp(0)=1$ and $\gamma_X(0)=0$. Thus $B_0=0$:
we recover precisely the open fibre.

We have recovered a particular dcpo from a reconstructible locale.
Could a different poset have given us the same locale?
The two chains of Section~\ref{sec:intro-scope} remind us why this
last question needs a separate answer.

\clearpage
\section{Representations and uniqueness}\label{sec:representations}

Let us return to $\mathbb N$ and $\mathbb N\cup\{\infty\}$.
Their Scott locales are isomorphic. If we are handed just this
locale, how are we to tell whether the point answering yes to every
nonempty open was present in the original order? We cannot. We can,
however, ask which choices of points could have been the original ones.

Throughout this section a \emph{representation} of $X$ is a poset $Q$
together with an isomorphism $\SL Q\to X$. We shall also ask how many
different orders occur if we forget the chosen isomorphism. It makes
no difference here whether we ask for order isomorphism or homeomorphism
of Scott spaces. A homeomorphism preserves and reflects the specialization
order, which is the given order by~\eqref{eq:principal}. Conversely an
order isomorphism and its inverse preserve all existing directed suprema.

\subsection{Which points does completion supply?}\label{sec:completion}

Write $j_Q:Q\to E(Q)$ for the dcpo-completion of Zhao and Fan
\cite[Theorems~1 and~2]{ZF}. It is an order embedding. Every
Scott-continuous map from $Q$ to a dcpo extends uniquely along $j_Q$
to a Scott-continuous map. In particular, take as target $\two$.
A map to $\two$ specifies a Scott open by its inverse image of $1$.
Thus restriction gives a bijection on Scott opens, hence a frame
isomorphism. Taking complements gives
\[
            j_Q^{-1}:C(E(Q))\xrightarrow{\ \cong\ }C(Q).
\]
In particular, a poset determined among all posets by its Scott
locale must already be a dcpo.

\begin{proposition}\label{prop:completion}
Under the identification of $\Sel(\SL Q)$ with $\kappa(C(Q))$,
there is an order embedding
\begin{equation}\label{eq:completion}
 d_Q:E(Q)\longrightarrow\Sel(\SL Q),\qquad
          z\longmapsto j_Q^{-1}[\down z].
\end{equation}
It preserves directed suprema, extends evaluation on $Q$ and is
onto exactly when $E(Q)$ is pre-sober.
\end{proposition}
\begin{proof}
The principal-ideal embedding of $E(Q)$ preserves directed suprema
by~\eqref{eq:idealjoin}. Its values are selected, and the isomorphism
$j_Q^{-1}$ carries selected elements bijectively to selected elements.
This proves the assertion about the image by the definition of
pre-sobriety. Since $j_Q$ reflects as well as preserves order, we get
\[
                d_Q(j_Q(q))=j_Q^{-1}[\down j_Q(q)]=\down q .\qedhere
\]
\end{proof}

For $Q=\mathbb N$, the additional selected point $\mathbb N$ is
$d_Q(\infty)$. For Johnstone's dcpo $J$, completion adds nothing,
yet $J$ itself is selected in $C(J)$ and is not principal.
Thus the points supplied by completion can be fewer than those
supplied by selection.

The adjunction of Theorem~\ref{thm:adjunction} also explains the role
of completion. Since $\SL j_Q$ is invertible, for any locale $X$,
\[
 \LS(\SL Q,X)\cong\LS(\SL E(Q),X)
   \cong\Dcpo(E(Q),\Sel(X))
   \cong\mathsf{Pos}_{\mathrm{Sc}}(Q,\Sel(X)),
\]
where the last set consists of the Scott-continuous maps. Each
bijection is natural. We can therefore start with an arbitrary poset
without changing the choice of points on the locale side.

\newpage
\subsection{Which choices of points give back the locale?}\label{sec:repbases}

Let $X$ be any locale and put $S=\Sel(X)$. Each representation
$h:\SL Q\to X$ singles out a subset of $S$, namely the images of
the evaluation points. Indeed~\eqref{eq:idealjoin} and the argument
following it use only directed suprema that exist, so evaluation is
selected also for an arbitrary poset. A locale isomorphism preserves
and reflects selection.

Suppose now that we have chosen $B\subseteq S$. Give $B$ its inherited
order. We have two ways of topologizing $B$. We can ask the points of
$B$ how they answer the opens of $X$, obtaining the topology
\[
               \tau_B=\{B\cap V_C:V\in\Om X\}.
\]
Or we can forget $X$ and form the intrinsic Scott topology $\sigma(B)$.
The specialization order of $\tau_B$ is the inherited order, but this
alone does not make the two topologies equal.

For $F\in\Cl(X)$ and $A\subseteq B$ write
\[
 \beta_B(F)=\{b\in B:c_b\subseteq F\},\qquad
 \alpha_B(A)=\bigvee_{b\in A}^{\Cl(X)}c_b .
\]
Thus $\beta_B(F)$ is the trace of $F$, and $\alpha_B(A)$ is the least
closed sublocale containing the points of $A$.

\begin{definition}\label{def:repbasis}
Call $B$ a \emph{Scott representation basis} of $X$ if
\begin{enumerate}[label=\textup{(\Alph*)},leftmargin=11mm]
\item[\textup{(J)}] $\alpha_B\beta_B(F)=F$ for every $F\in\Cl(X)$;
\item[\textup{(D)}] if $D\subseteq B$ is directed and $\sup_B D$ exists,
then $\sup_B D=\sup_S D$;
\item[\textup{(C)}] $\beta_B\alpha_B(A)=A$ for every $A\in C(B)$.
\end{enumerate}
Write $\Bsig(X)$ for the family of these bases.
\end{definition}

\begin{lemma}\label{lem:reptests}
Condition \textup{(J)} says precisely that the points of $B$ distinguish
opens of $X$. Conditions \textup{(D)} and \textup{(C)} say, respectively,
that $\tau_B\subseteq\sigma(B)$ and $\sigma(B)\subseteq\tau_B$.
\end{lemma}
\begin{proof}
The $\tau_B$-closed sets are the $\beta_B(F)$. Since
$\alpha_B(A)\subseteq F$ exactly when $A\subseteq\beta_B(F)$, we have
$\beta_B\alpha_B\beta_B=\beta_B$. Thus \textup{(J)} is equivalent to
injectivity of $\beta_B$, giving the first assertion by complements.

Every trace is lower. Under \textup{(D)} it is closed under existing
directed suprema by~\eqref{eq:directedpoints}. Conversely, suppose
every trace is Scott closed and let $b=\sup_B D$. The trace of
$c_{\sup_S D}$ contains $D$, hence $b$. Thus $b\le\sup_S D$, and the
reverse inequality follows since $b$ bounds $D$ in $S$.

Finally \textup{(C)} says that every Scott-closed set is a trace:
one direction is immediate, and the other follows from
$\beta_B\alpha_B\beta_B=\beta_B$.
\end{proof}

Thus \textup{(J)} asks whether we have enough points, while
\textup{(D)} and \textup{(C)} compare the two topologies in opposite
directions. In particular we may have enough points and still have
too few opens. For $X=\SL J$ and $B=S$, the evaluation points already
give \textup{(J)}, and \textup{(D)} is automatic. Yet the Scott open
of nonevaluation points in Example~\ref{ex:counit} shows that
\textup{(C)} fails. We shall also see what happens when
\textup{(D)} fails.

\newpage
\subsection{Forgetting the chosen isomorphism}\label{sec:reporbits}

Finch classified faithful topological representations of a closed-set
lattice by automorphism orbits of join bases
\cite[Theorems~4.3--4.6]{Finch}. Here we can confine our search to
selected points. We must also impose both topology tests, since the
topology is prescribed by the order.

\begin{main}[Scott representations and their isomorphisms]\label{thm:H}
Let $X$ be a locale.
\begin{enumerate}[label=\textup{(\roman*)}]
\item Each $B\in\Bsig(X)$ gives an isomorphism $e_B:\SL B\to X$ with
$e_B^*(V)=B\cap V_C$. Every representation $h:\SL Q\to X$ arises
in this way up to an order isomorphism $Q\to B$ carrying $q$ to
$h\eta_Q(q)$.
\item The order-isomorphism classes of posets representing $X$ are
classified by
\[
                        \Bsig(X)/\Aut(X).
\]
In fact every order isomorphism $f:B\to B'$ between bases extends
to a unique locale automorphism of $X$ acting on $B$ as $f$.
\end{enumerate}
\end{main}
\begin{proof}
Taking traces of opens preserves arbitrary joins and finite meets.
By Lemma~\ref{lem:reptests} it gives an isomorphism onto $\sigma(B)$.
On closed sublocales the inverse image is $\beta_B$, with inverse
$\alpha_B$. Evaluation gives $e_B\eta_B(b)=b$.

Conversely, put $\theta(q)=h\eta_Q(q)$ and $B=\theta[Q]$.
This is an order isomorphism onto $B$ since both evaluation and the
action of $h$ on points are order embeddings. For each $V\in\Om X$,
\[
                 \theta^{-1}[B\cap V_C]=h^*(V).
\]
The right side runs through $\sigma(Q)$ exactly once. Since $\theta$
is a Scott homeomorphism, the trace map is bijective onto $\sigma(B)$.
Thus $B$ passes all three tests, and $h=e_B\circ\SL\theta$.

An automorphism of $X$ acts on points by composition and carries
bases to bases by \textup{(i)}. Conversely the automorphism
\[
                   e_{B'}\circ\SL f\circ e_B^{-1}
\]
takes $b$ to $f(b)$. Two such extensions have the same inverse
images of opens since the points of $B$ distinguish opens. This proves
uniqueness and the orbit assertion.
\end{proof}

For the empty locale the only basis is empty. A locale admitting no
Scott representation has no bases. From here on we suppose that
$X$ has at least one representation.

Notice what happens if the isomorphism is specified in advance.
An isomorphism $h:\SL Q\to\SL P$ is induced by an order isomorphism
$Q\to P$ precisely when it takes the evaluation points of $Q$ onto
those of $P$. Indeed these images determine the order isomorphism
and then the inverse image of every open. Merely asking whether
$P\cong Q$ does not prescribe $h$.

\begin{example}[Two choices in the same orbit]\label{ex:orbit}
Take two disjoint copies of $\omega+1$, with no comparisons between
the copies. A directed set stays in one copy. Thus an open amounts
to a choice of one Scott open in each copy. Delete the limit from
the first copy, or delete it from the second. In either case
restriction recovers the same opens by Section~\ref{sec:intro-scope}.
The two bases differ, but interchanging the copies takes one to the
other. The identity of the locale does not take one basis to the
other, although the two representing orders are isomorphic.
\end{example}

\newpage
\subsection{Is there a largest choice of points?}\label{sec:greatestbasis}

Taking all of $S$ need not work, as $\SL J$ shows
(Example~\ref{ex:counit}). Let us take instead all the points that
occur in at least one representation. For $A\subseteq S$ write
$\langle A\rangle_d$ for the least subset of $S$ containing $A$
and closed under directed suprema computed in $S$. We do not require
it to be lower.

The following argument adapts the construction for two dcpo
representations in He, Lyu, Chen and Kou \cite[Lemmas~5.3--5.4]{HLCK}.
We work inside the selected points and allow arbitrary posets.

\begin{proposition}\label{prop:greatestbasis}
For any nonempty family of bases $(B_i)$,
$\langle\bigcup_i B_i\rangle_d$ is a basis. Consequently
\begin{equation}\label{eq:greatestbasis}
            M_X=\left\langle\bigcup_{B\in\Bsig(X)} B\right\rangle_d
\end{equation}
is the greatest basis and is a dcpo. For an individual basis $B$,
$\langle B\rangle_d$ is its dcpo-completion over $B$.
\end{proposition}
\begin{proof}
Put $M=\langle\bigcup_i B_i\rangle_d$. Condition \textup{(J)} follows
from any one $B_i$, and \textup{(D)} holds by construction.
Take $A\in C(M)$. Each $A\cap B_i$ is Scott closed in $B_i$ by
\textup{(D)} for $B_i$. We claim that
\[
                    \alpha_{B_i}(A\cap B_i)=\alpha_M(A).
\]
Indeed, for each $x\in A$, \textup{(J)} for $B_i$ expresses $c_x$
as the join of the $c_b$ with $b\in B_i$ below $x$. All these $b$
belong to $A$ by lowerness. The reverse inclusion is immediate.

Thus $A$ and $\beta_M\alpha_M(A)$ agree on every $B_i$ by
\textup{(C)} there. Both are Scott closed in $M$. The set where
membership in two Scott-closed sets agrees is closed under directed
suprema: a directed supremum belongs to either set exactly when all
members do. Hence they agree throughout $M$. This proves \textup{(C)}.

Finally $e_B\circ(\SL j_B)^{-1}:\SL E(B)\to X$ represents $E(B)$
by a basis containing $B$, closed under directed suprema by
\textup{(D)}. Conversely $B\hookrightarrow\langle B\rangle_d$ is
Scott continuous by \textup{(D)}. Extend it to $E(B)$ and compose
with the inclusion in $S$. By uniqueness this is the same embedding
of $E(B)$ in $S$, since both extend $B\hookrightarrow S$.
\end{proof}

In particular, the union in~\eqref{eq:greatestbasis} is already
closed under directed suprema: its closure is itself one of the
bases in that union. Thus a selected point belongs to $M_X$ exactly
when some representation realizes it as an evaluation.

For $X=\SL P$ with $P$ a dcpo, $M_X$ is the largest sub-dcpo of
the irreducible-set order containing the principal ideals for which
restriction recovers the Scott opens of $P$. Indeed a basis containing
the evaluations gives just such a restriction if it is a dcpo;
conversely if restriction from such a sub-dcpo $N$ is an isomorphism,
the resulting representation has basis exactly $N$. To see this,
take $F\in N$. The trace of $\down_N F$ on the principal ideals is
$\{p\in P:\down p\subseteq F\}=F$. Thus the point corresponding to
$F$ has closure $F$ itself. Theorem~\ref{thm:H} gives the assertion.
This identifies $M_X$ with the two-element reflection of
\cite[Theorem~7.14]{HLCK}. Our construction starts with the locale
alone, without fixing one of its presenting dcpos.

\newpage
\subsection{Which orders are we comparing?}\label{sec:repclasses}

A basis represents a dcpo exactly when it is closed under directed
suprema in $S$, by \textup{(D)}. Call it a \emph{dcpo basis} in that
case. Since every automorphism of $X$ fixes $M_X$ setwise, its orbit
is a singleton. Theorem~\ref{thm:H} now gives the following distinctions.

\begin{corollary}\label{cor:repclasses}
For a locale $X$ admitting a Scott representation:
\begin{enumerate}[label=\textup{(\roman*)}]
\item There is just one representing poset up to order isomorphism
if and only if $M_X$ is the only basis.
\item There is just one representing dcpo up to order isomorphism
if and only if $M_X$ is the only dcpo basis.
\item A pre-sober dcpo represents $X$ if and only if $X\in\LC$.
In that case its basis is necessarily $S=M_X$.
\end{enumerate}
\end{corollary}
\begin{proof}
In each of the first two cases a single orbit must be the orbit of
$M_X$. For the third, apply Theorem~\ref{thm:equivalence} and use the
fact that a locale isomorphism carries all selected points bijectively
to all selected points.
\end{proof}

Thus in either uniqueness assertion even a \emph{specified} locale
isomorphism between two such presentations comes from a unique order
isomorphism: both evaluation sets must be carried onto the greatest basis.

For a dcpo $P$ the second question for $\SL P$ is
$C_\sigma$-uniqueness in the sense of Zhao and Xu \cite{ZX}.
The comparison class matters here. For instance, He and Xu
\cite[Theorem~5.2 and Remark~5.4]{HX14} distinguish uniqueness within
the class of dcpos with property $M$ from uniqueness of a
quasicontinuous dcpo among all dcpos.

Chen and He \cite[Theorems~3.2, 3.6 and~3.7]{CH} characterize
$C_\sigma$-uniqueness using the two-element reflection.
In $M=M_X$ their two tests for a sub-dcpo $B$ are
\[
  \cl_{\Sigma M}(B\cap\down x)=\down x\quad(x\in M),\qquad
  B\cap\cl_{\Sigma M} A=\cl_{\Sigma B} A\quad(A\subseteq B).
\]
The first is \textup{(J)} on principal ideals, which suffices by
join-density of these ideals. The second says that the Scott topology
is inherited. For a sub-dcpo \textup{(D)} is automatic. For an
arbitrary suborder the equality of topologies includes the requirement
\textup{(D)}, which can fail.

\medskip
Can we pass from \textup{(ii)} to \textup{(i)} by testing just one
point at a time? For a dcpo $P$ put
\[
 T_p=P\setminus\{p\},\qquad I_p=\down p\setminus\{p\},\qquad
 U_p=\up p\setminus\{p\}.
\]
Call $p$ \emph{removable} if the inclusion $T_p\hookrightarrow P$
is Scott continuous and restriction induces an isomorphism
$\sigma(P)\to\sigma(T_p)$. The word \emph{restriction} matters.
An infinite antichain can be isomorphic to the order left after
deleting one point. Yet restriction loses the open singleton of that
point.

We shall prove that if $X$ admits two nonisomorphic representing
posets, then a point is removable from $M_X$. The first step is to
understand what a single deletion does to directed suprema.

\newpage
\subsection{What can go wrong on deleting a point?}\label{sec:repdeletion}

Suppose that a directed set $D$ approaches $p$ from strictly below.
If we delete $p$, the upper bounds that remain are precisely the
members of $U_p$. The supremum may disappear. More seriously, it
may move to a different point. There is also a third issue: a closed
set containing $D$ used to contain every point below $p$. What now
forces it to contain those points?

\begin{lemma}[The three tests for deleting a point]\label{lem:removable}
A point $p$ of a dcpo $P$ is removable if and only if
\begin{enumerate}[label=\textup{(\roman*)}]
\item some directed $D\subseteq I_p$ has supremum $p$ in $P$;
\item $U_p$ has no least element, allowing $U_p=\varnothing$;
\item every directed $D\subseteq I_p$ with $\sup_P D=p$ is dense
in the intrinsic Scott topology of $I_p$.
\end{enumerate}
In this case $T_p$ is not a dcpo.
\end{lemma}
\begin{proof}
If \textup{(i)} fails, $I_p$ itself is Scott closed in $P$.
It has the same restriction as $\down p$, so restriction is not
injective. Given \textup{(i)}, a least member of $U_p$ would be
$\sup_{T_p}D$, contradicting preservation of this supremum by the
inclusion. Conversely, under \textup{(ii)} any directed subset of
$T_p$ whose supremum in $P$ is $p$ has no supremum in $T_p$.
All other directed suprema are unchanged. This proves continuity
of the inclusion and, with \textup{(i)}, the last assertion.

Now assume \textup{(i)} and \textup{(ii)}. The set $I_p$ is the trace
of $\down p$, hence Scott closed in $T_p$. For a directed subset
of $I_p$ with an upper bound there, its supremum in $P$ is still
in $I_p$. Consequently the Scott-closed sets of $I_p$ are precisely
the Scott-closed sets of $T_p$ contained in $I_p$.

If restriction is onto on closed sets, any such set containing
$D$ as in \textup{(iii)} extends to a closed set of $P$ containing
$p$. It must therefore contain all of $I_p$. This proves necessity.

Conversely, let $F\in C(T_p)$. If $F$ contains no directed set
with supremum $p$ in $P$, it contains no element above $p$, by
\textup{(i)} and lowerness. Thus $F$ is lower and Scott closed in
$P$. Otherwise $F\cap I_p$ contains such a directed set, so
\textup{(iii)} gives $I_p\subseteq F$. Now $F\cup\{p\}$ is lower
and Scott closed in $P$: a directed set containing $p$ either has
greatest member $p$ or has a cofinal tail strictly above $p$ in $F$.
For a directed set contained in $F$ the only possible missing supremum
was $p$. This proves surjectivity. Extension is unique, since membership
of $p$ in a closed set is determined by containment of the directed
set in \textup{(i)}.
\end{proof}

Conditions \textup{(i)}, \textup{(ii)} and \textup{(iii)} account,
in order, for separation of opens, the preservation of existing
directed suprema and the recovery of all closed sets. In particular,
\textup{(iii)} tests a topology on the strict lower set alone.

There is a useful way to read this last condition. If $D$ approaches
$p$ from below, then in $P$ its Scott closure is $\down p$.
In $T_p$ we need its closure to be exactly $I_p$. Knowing all the
remaining upper bounds of $D$ does not settle this question. Can
we still recover every former predecessor of $p$ from $D$ without
using $p$?

\newpage
\subsection{From many missing points to one}\label{sec:repone}

Suppose a proper suborder $B$ of a dcpo $P$ already gives all the
opens of $P$ by restriction. One might try to put back the missing
points one by one. There is no reason, however, why a supremum should
not move at an intermediate stage. We work from the other end.

\begin{proposition}\label{prop:onewitness}
Let $B\subsetneq P$ with $P$ a dcpo. If the inclusion is Scott
continuous and restriction $\sigma(P)\to\sigma(B)$ is an isomorphism,
some $p\in P\setminus B$ is removable.
\end{proposition}
\begin{proof}
We first show that for some $x\in P$ the set $H=B\cap\up x$
has no least element. Otherwise let $r(x)$ be its least element
for each $x$. For $b\in B$ we have $r(x)\le b$ exactly when
$x\le b$. Thus $r:P\to B$ is left adjoint to the inclusion
$k:B\to P$, so preserves existing suprema. Both $kr$ and the
identity are Scott continuous and agree on $B$. The inverse images
of each open agree on $B$, hence agree on $P$ by injectivity of
restriction. Since $\Sigma P$ is $T_0$, $kr=\id_P$, a contradiction.

Fix such an $x$. Consider the nonempty set
\[
           K=\{z\in P:x\le z\text{ and }z\le h
                                     \text{ for every }h\in H\}.
\]
It contains $x$ and is closed under suprema of nonempty chains.
By Zorn's lemma take a maximal $p\in K$. No member of $K$ belongs
to $B$, since it would be least in $H$. Thus every $h\in H$ is
strictly above $p$. A least element of $U_p$ would itself belong to
$K$, contradicting maximality. This works also when $H$ is empty.

It remains to check \textup{(i)} and \textup{(iii)} of
Lemma~\ref{lem:removable}. The first holds since otherwise $I_p$ and
$\down p$ would be distinct closed sets with the same trace on $B$.
For the third let $F$ be Scott closed in $I_p$ and contain a directed
$D$ with $\sup_P D=p$. Then $F\cap B$ is Scott closed in $B$:
any directed supremum existing in $B$ is computed in $P$, and here
is below $p$ and distinct from it. Lift $F\cap B$ to a closed set
$G$ of $P$.

For every $y<p$, the sets $F\cap\down y$ and $G\cap\down y$ are
Scott closed in $P$ and agree on $B$. Indeed the supremum of any
directed subset of the first set is bounded by $y$ and so is computed
in $I_p$. Injectivity gives equality. Thus $F=G\cap I_p$. Now $D\subseteq G$
forces $p\in G$, so $F=I_p$, as required.
\end{proof}

\begin{theorem}[One-point criterion for uniqueness]\label{thm:onepoint}
Let $P$ be any poset and $X=\SL P$. The following are equivalent:
\begin{enumerate}[label=\textup{(\roman*)}]
\item for every poset $Q$, $\sigma(P)\cong\sigma(Q)$ implies
$P\cong Q$ as orders;
\item for every poset $Q$, $\sigma(P)\cong\sigma(Q)$ implies
$\Sigma P\cong\Sigma Q$ as spaces;
\item $M_X$ has no removable point.
\end{enumerate}
\end{theorem}
\begin{proof}
The first two assertions coincide by the opening observation of this
section. If \textup{(i)} fails, Corollary~\ref{cor:repclasses} gives
a basis $B\subsetneq M_X$. Its inclusion preserves existing directed
suprema by \textup{(D)} and induces the isomorphism $e_{M_X}^{-1}e_B$
by evaluation. Proposition~\ref{prop:onewitness} supplies a removable
point. Conversely a deletion gives a non-dcpo representing the same
locale as the dcpo $M_X$. They cannot both be isomorphic to $P$.
\end{proof}

\newpage
\subsection{Which limit points are indispensable?}\label{sec:repcontinuous}

For a pre-sober dcpo $P$ we may test $P$ itself, since $P$ already
represents $\SL P$ by the greatest basis. More generally, a dcpo $P$
is determined among all posets exactly when it is determined among
dcpos and has no removable point. Indeed, uniqueness among dcpos
identifies $P$ with $M_{\SL P}$, so Theorem~\ref{thm:onepoint} applies.
The converse follows since a deletion gives a non-dcpo.

For a continuous dcpo the test has a particularly simple form.
Recall that $a\ll b$ means that whenever a directed supremum is at
least $b$, some member is at least $a$. A dcpo is \emph{continuous}
if the elements way below each $b$ form a directed set with supremum
$b$. An element $b$ is \emph{compact} if $b\ll b$.

\begin{corollary}\label{cor:continuousunique}
A continuous dcpo is determined by its Scott locale among all posets
if and only if, for every noncompact element $p$, the set of elements
strictly above $p$ has a least member.
\end{corollary}
\begin{proof}
Every continuous dcpo is sober \cite[Introduction]{ZX}, so we may
test the given order. A compact $p$ cannot satisfy
Lemma~\ref{lem:removable}\textup{(i)}. Conversely, for a noncompact $p$ the
elements way below $p$ witness \textup{(i)}. For \textup{(iii)}
take any directed $D\subseteq I_p$ with supremum $p$. If $y<p$,
each element way below $y$ lies below a member of $D$. Thus a
Scott-closed subset of $I_p$ containing $D$ contains all these
approximants and hence their supremum $y$. Only \textup{(ii)} remains.
\end{proof}

\begin{example}[The two chains]\label{ex:twochains}
In $\omega+1$ the only noncompact point is the greatest element.
It can be deleted. In $\omega+2$ write $n<u<t$ for every finite
$n$. Again the finite elements are compact, and so is $t$, since
everything strictly below it is bounded by $u$. Both chains are
continuous: the finite elements approximate the limit, and each
compact element approximates itself. This time $t$ is least strictly
above $u$, so the second chain is determined among \emph{all} posets.

Indeed, deleting $u$ moves the supremum of the finite elements to
$t$. The open $\{t\}$ of the original chain remains open in the
subspace topology but is not Scott open in the remaining order.
The original Scott space is not $T_D$: the closure of $\{u\}$ with
$u$ removed is $\mathbb N$, which is not closed. Thus $T_D$ is not
necessary for uniqueness among Scott spaces.
\end{example}

\begin{example}[Two ways of approaching one point]\label{ex:repbranches}
Give two disjoint copies of $\mathbb N$ a common top $p$, with no
comparisons between the branches. This dcpo is sober: a proper
Scott-closed set consists of two finite initial segments, possibly
empty, and an irreducible one must be principal. The whole set is
$\down p$. Only $p$ can satisfy Lemma~\ref{lem:removable}\textup{(i)}.
It satisfies \textup{(ii)}, but each branch is closed in $I_p$ and
has supremum $p$ in the whole order. Thus \textup{(iii)} fails.
The order is determined among all posets.
\end{example}

In the first chain the missing supremum simply disappears. In the
second it moves. With two branches it disappears, but deleting it
allows us to close one branch without taking in the other. The Scott
locale records precisely this difference.

\clearpage
\section{Concluding remarks}\label{sec:conclusion}

\subsection{Who could have given the answers?}\label{sec:occurrence}

Let us return to the question with which we began. Suppose that we are
given a Scott locale $X$ and the answers of a point $x$ to all its opens.
Could an element of the original poset have given these answers? Must
there have been such an element?

Say that $x$ \emph{occurs} in a representation $h:\SL Q\to X$ if
$x=h\eta_Q(q)$ for some $q\in Q$. By Theorem~\ref{thm:H} and
Proposition~\ref{prop:greatestbasis} we can now lay out the possibilities:
\[
 \begin{array}{@{}ccccccc@{}}
 \displaystyle\bigcap_{B\in\Bsig(X)} B &\subseteq& M_X
                  &\subseteq& \Sel(X) &\subseteq& \Pt(X) \\[3pt]
 \text{\small occurs in every representation} &&
 \text{\small occurs in some representation} &&
 \text{\small selected points} && \text{\small all points}
 \end{array}
\]
The representation includes the choice of $h$. This is what allows us
to follow \emph{the same point} through different presentations of $X$.

Consider once more the prescription
\[
              x^*(V)=1\quad\Longleftrightarrow\quad V\ne 0_{\Om X} .
\]
In each of the following three locales it gives a selected point.

\emph{In every representation.} In the Sierpi\'nski locale $\Si$,
only the upper point distinguishes the open $\{1\}$ from the empty
open. Every representation must therefore contain it.

\emph{In some but not all.} In $\SL\mathbb N$, the point occurs as
the greatest element of $\mathbb N\cup\{\infty\}$ under the
isomorphism of Section~\ref{sec:intro-scope}. No natural number
gives these answers.

\emph{In none.} For $X=\SL J$, the point in question is $J$ itself.
Suppose it occurred in some representation. Then $M_X$ would contain
it as well as all the evaluations of elements of $J$. But $\{J\}$ is
Scott open in the selected order
(Example~\ref{ex:johnstonegeometry}), hence also in the dcpo basis
$M_X$ by \textup{(D)}. Since $M_X$ represents $X$, some open of $X$
would have trace $\{J\}$ on $M_X$. Yet the trace of every nonempty
open on $M_X$ contains an evaluation point of $J$.

Read the inclusions now from right to left. The first step has a geometric
meaning. Selection retains the points of continuity of the closure map
from the sobrification to the Scott space of the closed-set lattice
(Theorem~\ref{thm:A}). The example of Isbell's lattice shows what we
gain by this step alone. We discard every nonprincipal irreducible
closed set and recover the lattice, although its Scott space is not sober.

When do the selected points give exactly $M_X$? Precisely when $X$ is
reconstructible (Corollary~\ref{cor:repclasses}). Here lies the force
of the Stone-type equivalence~\eqref{eq:duality}. We recover a pre-sober
dcpo, and the locale maps preserving selection correspond exactly to
Scott-continuous maps between the recovered orders. In restricting the
maps we have lost none of the opens: both points of $\Si$ are selected,
so every map to $\Si$ preserves selection.

Finally, equality on the left says that there is only one basis. By
Corollary~\ref{cor:repclasses} this is precisely uniqueness up to order
isomorphism among \emph{all} posets. By Theorem~\ref{thm:onepoint},
if uniqueness fails, we can exhibit two such orders differing by just
one point: $M_X$ and $M_X\setminus\{p\}$ for a removable $p$.

\newpage
\subsection{What does the gluing contribute?}\label{sec:gluingconclusion}

Suppose that we have reconstructed the pieces of a locale. Have we
thereby reconstructed the whole? For an open cover the answer is yes.
Even the two requirements on the counit can be checked separately on
the cover. For maps, we can check
preservation of selection on an open cover of the source and assemble
maps which agree on the overlaps
(Theorems~\ref{thm:F} and~\ref{thm:G}).

Now take an open sublocale $U$ and its closed complement $Z$. We know
from Theorem~\ref{thm:B} and Proposition~\ref{prop:fibres} how to
pass from a reconstructible locale to these two pieces. Why should
the way back present a difficulty? Although $U$ and $Z$ are disjoint,
the closure of a part of $U$ can meet $Z$. Here the
question is how much of that closure the order between the pieces
already forces. For a closed $F$ of $U$, each selected point $x$ in
$F$ contributes its own trace $T_X(c_x)$ on $Z$. Take the least
closed sublocale of $Z$ containing all these contributions. Is there
anything left to add?

For reconstructible pieces, Theorem~\ref{thm:C} says that the answer
is no for every $F$ precisely when the gluing is reconstructible.
If the answer is yes for even one $F$, we can exhibit a missing Scott
open. In the order $P_X$ of the points selected on the two pieces,
take the complement of the Scott-closed set represented by the pair
$(F,T_X^\sharp(F))$.

Correction supplies all the Scott opens of this order. It gives the
unique admissible gluing of the two pieces with the prescribed
comparisons between them (Corollary~\ref{cor:fixedcorrection}). The
significance of allowing the pieces to vary is that we can also
characterize the correction by maps into $X$. Every map $f:W\to X$
over $\Si$, with $W$ reconstructible and both fibre maps preserving
selection, factors uniquely through $r_X:JRX\to X$ in $\MC$
(Theorems~\ref{thm:D} and~\ref{thm:E}).

Let us finish by asking how the gluing can affect the answer to our
first question. Take as closed piece the Scott locale of the chain
$A=\mathbb N\cup\{u\}$, where $u=\sup\mathbb N$, and as open piece
the one-point locale with point $t$. Consider two choices for the
closed section below $t$:
\[
                 \rho_0(t)=\varnothing,\qquad \rho_1(t)=A .
\]
Both gluings are admissible by Proposition~\ref{prop:sections}.
In the first, $t$ is incomparable with every member of $A$. We may
omit $u$ just as we could in $A$ alone: an open is specified by a
Scott open of $A$ and the independent choice of whether to include $t$.
On deleting $u$, restriction acts on the first choice by the
isomorphism of Section~\ref{sec:intro-scope} and leaves the second
untouched.

In the second, we have $n<u<t$ for every $n\in\mathbb N$. This is
$\omega+2$, in which $u$ occurs in every representation
(Example~\ref{ex:twochains}). What would happen if we omitted it?
The finite elements would now have supremum $t$. The singleton
$\{t\}$, formerly Scott open, would cease to be so.

Nothing has changed below $u$. Yet the open which tells us that we
cannot dispense with $u$ lies entirely in the other piece.


\clearpage
\begin{thebibliography}{99}
\bibitem{CH} Y. Chen and X. He, $C_\sigma$-unique dcpos: intrinsic characterizations and counterexamples, preprint, 2026. \href{https://arxiv.org/abs/2609.40191v1}{arXiv:2609.40191v1}.
\bibitem{FM} P. F. Faul and G. R. Manuell, Artin glueings of frames as semidirect products, \emph{J. Pure Appl. Algebra} \textbf{224} (2020), no. 8, 106334. \href{https://doi.org/10.1016/j.jpaa.2020.106334}{doi:10.1016/j.jpaa.2020.106334}.
\bibitem{Finch} P. D. Finch, On the lattice equivalence of topological spaces, \emph{J. Austral. Math. Soc.} \textbf{6} (1966), no. 4, 495--511. \href{https://doi.org/10.1017/S1446788700004973}{doi:10.1017/S1446788700004973}.
\bibitem{HLCK} X. He, Z. Lyu, Y. Chen and H. Kou, The reflective hull of the two-element chain in $\mathsf{DCPO}$: properness, maximal $\Gamma$-faithfulness, and an internal reflection formula, preprint, 2026. \href{https://arxiv.org/abs/2608.23128v1}{arXiv:2608.23128v1}.
\bibitem{HX14} Q. Y. He and L. S. Xu, C-algebraicity of Scott-closed lattices and its applications, \emph{Applied Mathematics: A Journal of Chinese Universities, Series A} \textbf{29} (2014), no. 3, 369--374 (in Chinese).
\bibitem{HXY16} Q. He, L. Xu and L. Yang, QC-continuity of posets and the Hoare powerdomain of QFS-domains, \emph{Topology Appl.} \textbf{197} (2016), 102--111. \href{https://doi.org/10.1016/j.topol.2015.10.007}{doi:10.1016/j.topol.2015.10.007}.
\bibitem{HK} R. Heckmann and K. Keimel, Quasicontinuous domains and the Smyth powerdomain, \emph{Electron. Notes Theor. Comput. Sci.} \textbf{298} (2013), 215--232. \href{https://doi.org/10.1016/j.entcs.2013.09.015}{doi:10.1016/j.entcs.2013.09.015}.
\bibitem{HGJX} W. K. Ho, J. Goubault-Larrecq, A. Jung and X. Xi, The Ho--Zhao problem, \emph{Log. Methods Comput. Sci.} \textbf{14} (2018), no. 1, article 7. \href{https://doi.org/10.23638/LMCS-14(1:7)2018}{doi:10.23638/LMCS-14(1:7)2018}.
\bibitem{HZ} W. K. Ho and D. Zhao, Lattices of Scott-closed sets, \emph{Comment. Math. Univ. Carolin.} \textbf{50} (2009), no. 2, 297--314. \url{https://cmuc.karlin.mff.cuni.cz/pdf/cmuc0902/hozhao.pdf}.
\bibitem{Isbell82} J. R. Isbell, Completion of a construction of Johnstone, \emph{Proc. Amer. Math. Soc.} \textbf{85} (1982), no. 3, 333--334.
\bibitem{Johnstone81} P. T. Johnstone, Scott is not always sober, in \emph{Continuous Lattices}, Lecture Notes in Mathematics 871, Springer, Berlin--Heidelberg, 1981, 282--283.
\bibitem{Johnstone} P. T. Johnstone, \emph{Stone Spaces}, Cambridge Studies in Advanced Mathematics 3, Cambridge University Press, Cambridge, 1982.
\bibitem{Niefield} S. Niefield, The glueing construction and double categories, \emph{J. Pure Appl. Algebra} \textbf{216} (2012), nos. 8--9, 1827--1836.
\bibitem{PP} J. Picado and A. Pultr, \emph{Notes on point-free topology}, \S\S3.5--3.6 and 5.5. \url{https://www.mat.uc.pt/~picado/publicat/LLNchapter.pdf}.
\bibitem{ZhaoJ} D. Zhao, Johnstone's non-sober dcpo and extensions, \emph{Int. J. Topol.} \textbf{2} (2025), no. 1, article 3. \href{https://doi.org/10.3390/ijt2010003}{doi:10.3390/ijt2010003}.
\bibitem{ZF} D. Zhao and T. Fan, Dcpo-completion of posets, \emph{Theoret. Comput. Sci.} \textbf{411} (2010), nos. 22--24, 2167--2173. \href{https://doi.org/10.1016/j.tcs.2010.02.020}{doi:10.1016/j.tcs.2010.02.020}.
\bibitem{ZX} D. Zhao and L. Xu, Uniqueness of directed complete posets based on Scott closed set lattices, \emph{Log. Methods Comput. Sci.} \textbf{14} (2018), no. 2, article 10, 1--12. \href{https://doi.org/10.23638/LMCS-14(2:10)2018}{doi:10.23638/LMCS-14(2:10)2018}.
\end{thebibliography}
\end{document}